\documentclass[11pt,reqno]{amsart}
\usepackage[a4paper,margin=22mm,headheight=13pt,headsep=6mm]{geometry}
\usepackage{amsmath,amssymb,amsthm,mathtools}
\usepackage{microtype,needspace}
\usepackage[shortlabels]{enumitem}
\usepackage{xcolor,tikz}
\definecolor{ink}{RGB}{21,65,105}
\definecolor{pine}{RGB}{0,110,103}
\usepackage[unicode,colorlinks=true,linkcolor=ink,citecolor=pine,urlcolor=ink]{hyperref}
\hypersetup{pdftitle={Graph packing and fractional chromatic number},pdfauthor={}}
\newtheorem{theorem}{Theorem}[section]
\newtheorem{lemma}[theorem]{Lemma}

\theoremstyle{definition}
\newtheorem{conjecture}[theorem]{Conjecture}

\newcommand{\E}{\mathbb E}
\renewcommand{\Pr}{\mathbb P}
\newcommand{\ind}{\mathbf 1}
\newcommand{\parhead}[1]{\par\medskip\noindent\textbf{#1}\enspace}
\newcommand{\wh}{\widehat}
\newcommand{\eps}{\varepsilon}
\newcommand{\col}{\chi_f}
\newcommand{\de}{\Delta}

\title{Graph packing and fractional chromatic number}

\author{Dong Yeap Kang}
\author{Jaehoon Kim}
\author{Lu-Ming Zhang}
\thanks{J.~Kim and D.~Y.~Kang are supported by the National Research Foundation of Korea (NRF) grant funded by the Korea government (MSIT) No. RS-2023-00210430.}
\date{}
\begin{document}
\begin{abstract}
Let $H$ and $G$ be graphs on $n$ vertices with maximum degrees $\de(H),\de(G)\geq1$, and
let $\de_0=\min\{\de(H),\de(G)\}$. If one of them has fractional chromatic number at most
$r\geq2$, then $H$ and $G$ pack whenever
\[
 \de(H)\de(G)\leq cn\max\left\{1,\frac{\log\de_0}{\log r}\right\}
\]
for an absolute constant $c>0$. This answers a question of Allen, B\"ottcher,
Skokan and Sudakov for graphs of bounded chromatic number. The bound is sharp up to
an absolute constant even when both graphs have chromatic number at most $r$. It
suffices that every neighborhood in one of the graphs induces a graph of fractional
chromatic number at most $r$, so triangle-free graphs admit the same logarithmic
improvement as bipartite graphs. For arbitrary graphs, a simpler version of the proof
gives a packing when $\de_0$ is sufficiently large and
\[
 \de(H)\de(G)\leq(1-\de_0^{-1/100})n.
\]
\end{abstract}
\maketitle

\section{Introduction}\label{sec:intro}

Two simple graphs $H$ and $G$ on $n$ vertices \emph{pack} if there is a bijection
from $V(H)$ to $V(G)$ that maps every edge of $H$ to a nonedge of $G$.
Equivalently, $\overline G$ contains a spanning copy of $H$.
How large can the product $\de(H)\de(G)$ of maximum degrees be while a packing is still guaranteed?

Sauer and Spencer~\cite{SS}, and independently Catlin~\cite{Cat}, proved that
$2\de(H)\de(G)<n$ suffices.
Bollob\'as and Eldridge~\cite{BE} and Catlin~\cite{Cat} conjectured the following.

\begin{conjecture}[Bollob\'as--Eldridge--Catlin]\label{con:BEC}
Let $H$ and $G$ be graphs on $n$ vertices. If
\[
 (\de(H)+1)(\de(G)+1)\leq n+1,
\]
then $H$ and $G$ pack.
\end{conjecture}

For both maximum degrees at least $300$, Kaul, Kostochka and Yu~\cite{KKY08} raised the sufficient bound to $(\de(H)+1)(\de(G)+1)\leq 0.6n+1$. 
Kim and Liu~\cite{KL} proved this conjecture asymptotically: for every $\eps>0$ and all sufficiently large $n$, the bound $(1-\eps)n$ in place of $n+1$ suffices.
The conjecture is known when $\Delta(H)\leq2$~\cite{AB} (see also~\cite{AF}). For all sufficiently large $n$, it also holds whenever one of the two maximum degrees is bounded~\cite{KL, LY}. This includes the cases $\Delta(H)=3$~\cite{CSS} and bipartite $H$ of bounded maximum degree~\cite{Csa}, proved earlier for large $n$.
We refer to the survey of Kierstead, Kostochka and Yu~\cite{KKY09} for more on packing problems.

The following example shows that $n+1$ in the conjecture cannot be replaced by $n+2$.
Let $H$ be a disjoint union of $t<n$ cliques, and let $G$ consist of a $K_{t+1}$ and
isolated vertices. A packing would map at most one vertex of each clique of $H$ into
the clique in $G$, so the graphs do not pack. If all cliques of $H$ have the same
order, then $n=t(\de(H)+1)$, so $\de(H)\de(G)=\de(H)t<n$. If moreover $H$ is a perfect
matching, then
\[
 (\de(H)+1)(\de(G)+1)=n+2.
\]

In the clique example, $\chi(H)=\de(H)+1$ can be arbitrarily large. How much larger
can the product be if one graph has small chromatic number?
For bipartite $H$, Allen, B\"ottcher, Skokan and Sudakov~\cite{ABSS} proved that
\[
 \de(H)\de(G)\leq cn\log\de(H)
\]
suffices, for an absolute constant $c>0$ and for sufficiently large $\de(H)$ and $n$ with $\de(H)\leq 0.001n^{1/5}$.
They showed that the factor $\log\de(H)$ is best possible up to a constant.
They asked whether the same improvement by a factor $\Theta(\log\de(H))$ holds for graphs of bounded chromatic number and whether it holds for triangle-free graphs.
The corresponding question for triangle-free graphs, without any restriction relating the maximum degree to $n$, had been posed earlier by Cames van Batenburg and Kang~\cite{CK}. They asked whether, for triangle-free $H$ with $\de(H)$ sufficiently large, a condition of the form $\de(H)(\de(G)+1)\leq cn\log\de(H)$ with a constant $c>0$ suffices.

We answer both questions of Allen, B\"ottcher, Skokan and Sudakov~\cite{ABSS}.
Moreover, for $H$ of chromatic number at most $r$, we determine up to a constant factor how large $\de(H)\de(G)$ can be while a packing is still guaranteed, even when $r$ grows.
In fact, a bound on the~\emph{fractional chromatic number} $\chi_f$ suffices.
Recall (see~\cite{SU}) that for a graph $J$ and $r>0$, we have $\chi_f(J)\le r$ if and only if $J$ admits a random independent set containing each vertex with
probability at least $1/r$.
Choosing a uniformly random color class
of a proper coloring shows that $\col(J)\leq\chi(J)$.
For real $r\geq2$ and $s\geq0$, write
\[
    L_r(s)=\max\left\{1,\frac{\log s}{\log r}\right\},
\]
where $\log0=-\infty$. Since $r$ will always be clear from the context, we write $L(s)$ for $L_r(s)$.
For graphs $H$ and $G$ on $n$ vertices, we always write
\[
 \de_0=\de_0(H,G)=\min\{\de(H),\de(G)\}\qquad\text{and}\qquad\rho=\rho(H,G)=\frac{\de(H)\de(G)}n.
\]
Throughout, the constants implicit in $O(\cdot)$, $\Omega(\cdot)$ and $\Theta(\cdot)$ are absolute.

\begin{theorem}\label{thm:main}
There are absolute constants $c>0$ and $C\geq1$ such that the following holds for all
positive integers $n$ and all real $r\geq2$.\footnote{We have checked that one may take $c=10^{-5}$ and $C=10^{10}$. These values also suffice in Theorems~\ref{thm:local} and~\ref{thm:sharp}, respectively. We have made no attempt to optimize these constants.}
\begin{enumerate}[\upshape(i),leftmargin=*,itemsep=3pt]
\item\label{part:pack}
Any two graphs $H$ and $G$ on $n$ vertices with $\col(H)\leq r$ pack if
$\de(H)\de(G)\leq cnL(\de_0)$.
\item\label{part:nopack}
For any desired values of $\de(H)$ and $\de(G)$ with $1\leq\de(H),\de(G)<n$ and
$\de(H)\de(G)\geq CnL(\de_0)$, there are graphs $H$ and $G$ on $n$ vertices with these maximum degrees and chromatic numbers at most $r$ that do not pack.
\end{enumerate}
\end{theorem}

In~\ref{part:pack}, $H$ may have the larger maximum degree. For $\de_0\leq r$, we have
$L(\de_0)=1$, so the bound on $\de(H)\de(G)$ is $\Theta(n)$, as is the
Sauer--Spencer bound. In Section~\ref{sec:sharp}, we prove~\ref{part:nopack} in a
stronger form, Theorem~\ref{thm:sharp}, with $L(n/\max\{\de(H),\de(G)\})$ in place of
$L(\de_0)$. This form is stronger, since $\de(H)\de(G)\geq n$ in~\ref{part:nopack} gives
$n/\max\{\de(H),\de(G)\}\leq\de_0$.

In~\ref{part:pack}, it suffices that the subgraph $H[N_H(z)]$ induced by each neighborhood $N_H(z)$
has small fractional chromatic number. The random independent sets of these subgraphs
need not come from one random independent set of $H$.

\begin{theorem}\label{thm:local}
There is an absolute constant $c>0$ such that the following holds for all positive
integers $n$ and all real $r\geq2$. Let $H$ and $G$ be graphs on $n$ vertices with
\[
    \col(H[N_H(z)])\leq r\qquad\text{for every }z\in V(H).
\]
Then $H$ and $G$ pack if $\de(H)\de(G)\leq cnL(\de_0)$.
\end{theorem}

Theorem~\ref{thm:local} implies Theorem~\ref{thm:main}\ref{part:pack}, with the same $c$. It also applies with $r=2$ to every triangle-free graph $H$, whose neighborhoods are independent sets.
Theorem~\ref{thm:local} is also sharp
up to an absolute constant, as both graphs in the examples of
Theorem~\ref{thm:main}\ref{part:nopack} have chromatic number at most $r$ and hence
satisfy its condition.

Theorem~\ref{thm:local} can also be applied to bound the chromatic number.
Let $H$ be a graph on $m$ vertices with maximum degree $d\geq2$ that satisfies the condition of Theorem~\ref{thm:local}, and let $s=\lceil d/(cL(d))\rceil$.
Consider the union of $s$ disjoint copies of $H$, which also satisfies this condition, and the union of $s$ disjoint copies of $K_m$. These graphs have $sm$ vertices and maximum degrees $d$ and $m-1$. As $m\geq d+1$, we have $\de_0=d$, and by the choice of $s$ we have $d(m-1)<dm\leq csmL(d)$, so they pack by Theorem~\ref{thm:local}.
In a packing, the preimages of the copies of $K_m$ are independent sets, so we deduce that $\chi(H)\leq s=O(d\log r/\log d)$. This extends the non-list form of a theorem of Johansson~\cite{Joh} (see~\cite[Section~6 of the arXiv version]{BGG}), who proved the same bound for the list chromatic number of graphs whose neighborhoods are $r$-colorable.
Davies, Kang, Pirot and Sereni~\cite[Theorem~29]{DKPS} had already proved a sharper bound on the correspondence chromatic number when $r=d^{o(1)}$, under the weaker condition that every neighborhood has Hall ratio at most $r$.\footnote{The Hall ratio of a graph $J$ is the largest value of $|V(J')|/\alpha(J')$ over the subgraphs $J'$ of $J$, and it is at most $\col(J)$.}

In terms of minimum degree, an $n$-vertex graph $F$ contains an $n$-vertex graph $H$ if and only if $H$ packs with $\overline F$, and $\delta(F)=n-1-\de(\overline F)$. For an integer $1\leq\de<n/2$, let $\mathcal H$ be the family of $n$-vertex graphs $H$ with $\de(H)\leq\de$ and $\col(H)\leq r$, and let $\tau(\mathcal H)$ be the least integer $\tau$ such that every $n$-vertex graph $F$ with $\delta(F)\geq\tau$ contains every $H\in\mathcal H$.
Combining Theorems~\ref{thm:main}\ref{part:pack} and~\ref{thm:sharp} with~\cite{SS} gives\footnote{For this deduction, note that $a/L(a)\leq2a'/L(a')$ for real numbers $1\leq a\leq a'$, so if the inequality $\de(H)\de(G)\leq cnL(\de_0)$ of Theorem~\ref{thm:main}\ref{part:pack} holds with $c/2$ in place of $c$ for some values of $\de(H)$ and $\de(G)$, then it holds as stated for all smaller positive values.
Moreover, let $\de(H)=\de$ and $\de(G)=\de'$, where $G=\overline F$. If $\de'<n/(2\de)$, then $H$ and $G$ pack by~\cite{SS}. Otherwise, the factors $L(n/\max\{\de,\de'\})$ of Theorem~\ref{thm:sharp}, $L(\min\{\de,n/\de\})$ of~\eqref{eq:threshold} and $L(\de_0)=L(\min\{\de,\de'\})$ of Theorem~\ref{thm:main}\ref{part:pack} satisfy $L(n/\max\{\de,\de'\})\leq2L(\min\{\de,n/\de\})\leq4L(\de_0)$.}
\begin{equation}\label{eq:threshold}
    \tau(\mathcal H) = \left(1 - \Theta\left(\frac{L\bigl(\min\{\de,n/\de\}\bigr)}{\de}\right)\right)n.
\end{equation}
The estimate~\eqref{eq:threshold} also holds if the condition $\col(H)\leq r$ in the definition of $\mathcal H$ is replaced by $\chi(H)\leq r$, and, with $r=2$, if it is replaced by the condition that $H$ is triangle-free. In the latter case, Theorem~\ref{thm:local} replaces Theorem~\ref{thm:main}\ref{part:pack}.

For the family of all $n$-vertex graphs $H$ with $\de(H)\leq\de$, the corresponding threshold is $(1-\Theta(1/\de))n$, by~\cite{SS} and the clique example after Conjecture~\ref{con:BEC}. The estimate~\eqref{eq:threshold} lies between this threshold, which is the subject of the Bollob\'as--Eldridge--Catlin conjecture, and that of the bandwidth theorem of B\"ottcher, Schacht and Taraz~\cite{BST}. For bounded $\de$, bandwidth\footnote{The bandwidth of a graph $H$ is the least $b$ such that the vertices of $H$ can be labeled $1,\dots,|V(H)|$ with $|i-j|\leq b$ for every edge $ij$.} $o(n)$ and $r$-colorability together bring the threshold down to $(1-1/r+o(1))n$, independent of $\de$. Bandwidth $o(n)$ alone gives no improvement over $(1-\Theta(1/\de))n$, as a disjoint union of cliques of order at most $\de+1$ has bandwidth at most $\de$. By contrast, $\col(H)\leq r$ alone yields the intermediate factor $L(\min\{\de,n/\de\})$, extending the range $\de(H)\leq0.001n^{1/5}$ of~\cite{ABSS} for bipartite $H$ to $\de(H)\leq\sqrt n$.

Let $\eps>0$. For triangle-free $H$ with $\de(H)\leq n^{1-\eps}$, the variant of~\eqref{eq:threshold} above shows that $\de(H)\de(G)\leq c_\eps n\log\de(H)$ suffices, where $c_\eps>0$ depends only on $\eps$.
Without such a restriction on $\de(H)$, the question of~\cite{CK} has a negative answer, since for every $c>0$ and all sufficiently large $n$, Theorem~\ref{thm:sharp} with $r=2$ gives bipartite graphs $H$ and $G$ with $\de(H)=\lfloor n/4\rfloor$ and $\de(G)=O(1)$ that do not pack, although $\de(H)(\de(G)+1)\leq cn\log\de(H)$.

Kim and Liu~\cite{KL} proved that for each $0<\eps<1$ there is $d_0$ such that $\de(H)\de(G)\leq(1-\eps)n$ suffices for every $n$ if $\de_0\geq d_0$. The bound on $d_0$ in their proof involves repeated application of a tower function.
A simpler version of our proof shows that $d_0$ may be taken polynomial in $1/\eps$.

\begin{theorem}\label{thm:bec}
Let $H$ and $G$ be graphs on $n$ vertices. If $\de_0$ is sufficiently large and
\[
 \de(H)\de(G)\leq(1-\de_0^{-1/100})n,
\]
then $H$ and $G$ pack.
\end{theorem}

Thus $d_0=C_0\eps^{-100}$ suffices, for an absolute constant $C_0$. Kim and
Liu~\cite{KL} ask whether $d_0=O(1/\eps)$ suffices for every $n$.

\parhead{Notation.}
For a graph $J$ and $z\in V(J)$, we write $N_J(z)$ for the neighborhood of $z$ and
$N_J[z]=N_J(z)\cup\{z\}$, and $\ind[\cdot]$ for an indicator.
We usually write $x,y,z$ for vertices of $H$ and $u,v$ for vertices of $G$,
and $X,Y,Z\subseteq V(H)$ and $U\subseteq V(G)$ for subsets of their vertices.
We view $V(H)\times V(G)$ as a matrix with rows $V(H)$ and columns $V(G)$, and the
entry $(x,u)$ stands for placing $x$ at $u$. For a matrix $A$ on $X\times U$, we
write $A_x(u)$, or $A_e$ where $e=(x,u)$, for its $(x,u)$-entry. A \emph{line} is a row or a column, and we write $e\in i$ if the entry $e$ lies in the line $i$.
Entries $(x,u),(y,v)$ are \emph{incompatible} if $xy\in E(H)$ and
$uv\in E(G)$, and \emph{compatible} otherwise.\footnote{In particular, since the graphs are simple, two distinct entries $(x,u),(y,v)$ with $x=y$ or $u=v$ are compatible in this terminology. We say that they~\emph{conflict} because they share a line.}
A \emph{partial packing} is a
bijection $\pi$ between subsets of $V(H)$ and $V(G)$ that maps edges to nonedges,
and an entry is compatible with $\pi$ if it is compatible with each entry $(y,\pi(y))$.
Logarithms are natural unless indicated otherwise.

We organize the rest of the paper as follows.
Section~\ref{sec:outline} outlines the proofs.
We place the vertices of $H$ in rounds, and in Section~\ref{sec:round}, we reduce Theorem~\ref{thm:local} to Lemma~\ref{lem:round} on a single round and Lemma~\ref{lem:finish} on completing the packing after the last round.
Section~\ref{sec:repeat} proves Lemma~\ref{lem:round} using Lemma~\ref{lem:outcome}, which Section~\ref{sec:conc} proves, and Section~\ref{sec:finish} proves Lemma~\ref{lem:finish}.
Section~\ref{sec:sharp} gives the examples of Theorem~\ref{thm:main}\ref{part:nopack}. Section~\ref{sec:bec} proves
Theorem~\ref{thm:bec}. A reader who accepts Lemma~\ref{lem:outcome} can skip Section~\ref{sec:conc}.

\section{Proof outline}\label{sec:outline}

Imagine that we map the vertices of $H$ to $V(G)$ independently at random, so that $x$
maps to $u$ with probability proportional to a \emph{weight} $w_x(u)\geq0$, the
$(x,u)$-entry of a matrix on $V(H)\times V(G)$. This map may have too many \emph{conflicts}, pairs of entries that share a line or that are incompatible.
We will place only a small fraction of the vertices at a time, choosing their entries at random with few chosen entries expected on every line, which makes pairs sharing a line rare, so the difficulty lies in the
incompatible pairs. Given that $x$ maps to $u$, the expected number of edges $xy$ of $H$
sent onto edges $uv$ of $G$ is
\[
 \sum_{y\in N_H(x)}\sum_{v\in N_G(u)}\frac{w_y(v)}{\sum_{v'}w_y(v')},
\]
which equals $\deg_H(x)\deg_G(u)/n\leq\rho$ when all weights
are one. The Sauer--Spencer theorem applies when $\rho<1/2$, while we allow $\rho$ as large as
$\Theta(\log\de_0/\log r)$. Hence we look for better weights, which lower the expected number of incompatible pairs.

We start from unit weights and look for better weights in rounds. Each round chooses entries at random, changes the weights, and in a suitable outcome fixes the images of a
small fraction of the remaining vertices and deletes their rows and columns. Before
deletion, each new weight has the same expectation as the old one, and hence so does every
row and column sum, while the expectation of the product of the weights of any two
incompatible entries does not increase. If each column is deleted independently with the same
probability, deletion then removes incompatible pairs faster than it lowers the row sums.
Indeed, for two remaining rows $x$ and $y$, a term $w_x(u)$ of the row sum of $x$
survives if the column $u$ remains, while an incompatible pair $(x,u),(y,v)$ survives
only if both $u$ and $v$ remain.

For now, we call the row and column sums of the weights divided by $n$ the \emph{line
sums}. For an edge $xy$ of $H$ between remaining rows, the \emph{edge sum} is
\[
 E_{xy}=\frac1{\de(G)n}\sum_{(u,v)}w_x(u)w_y(v),
\]
over the ordered pairs $(u,v)$ of remaining columns with $uv\in E(G)$. Edge sums of edges
of $G$ are defined in the same way, with $\de(H)n$ in place of $\de(G)n$. If we divide the
sum by the product of the row sums of $x$ and $y$ instead, we obtain the probability that
the map above sends $xy$ onto an edge of $G$. Our aim is to change the weights so that,
over a round, the edge sums decrease faster than the line sums.

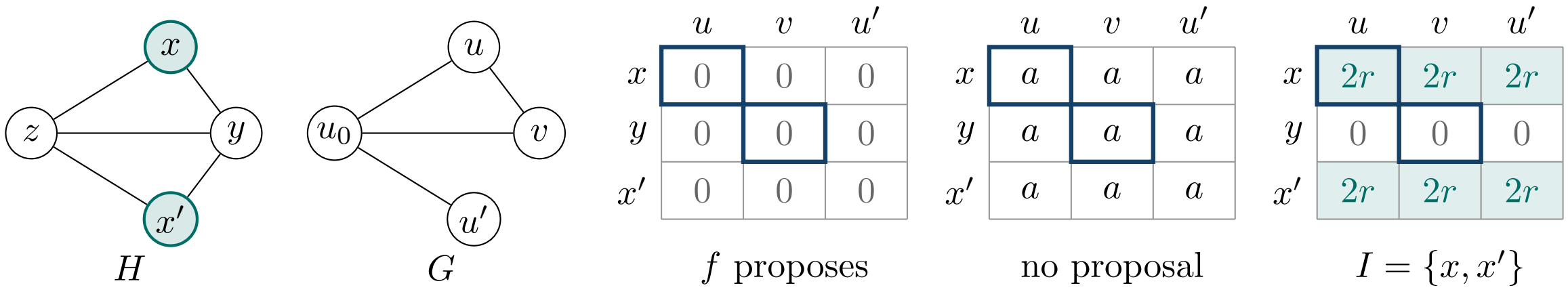
\begin{figure}[tb]
\centering
\begin{tikzpicture}[x=.8cm,y=.56cm,font=\small,
  pt/.style={circle,draw,fill=white,inner sep=1.2pt,minimum size=5mm},
  chosen/.style={pt,draw=pine,thick,fill=pine!15}]
\node[pt] (z) at (0,1.5) {$z$};
\node[chosen] (x) at (1.7,3) {$x$};
\node[pt] (y) at (2.5,1.5) {$y$};
\node[chosen] (xx) at (1.7,0) {$x'$};
\draw (z)--(x) (z)--(y) (z)--(xx) (x)--(y) (y)--(xx);
\node[pt] (u0) at (3.7,1.5) {$u_0$};
\node[pt] (u) at (5.4,3) {$u$};
\node[pt] (v) at (6.2,1.5) {$v$};
\node[pt] (uu) at (5.4,0) {$u'$};
\draw (u0)--(u) (u0)--(v) (u0)--(uu) (u)--(v);
\node at (1.2,-.85) {$H$};
\node at (5,-.85) {$G$};
\foreach \panel/\shift in {0/6.15,1/9.35,2/12.55}{
\begin{scope}[xshift=\shift cm]
\ifnum\panel=2
  \fill[pine!12] (0,0) rectangle (3,1) (0,2) rectangle (3,3);
\fi
\foreach \i in {0,...,3}{\draw[black!40] (\i,0)--(\i,3) (0,\i)--(3,\i);}
\foreach \j/\name in {.5/u,1.5/v,2.5/u'}{
  \node[above] at (\j,3) {$\name$};
  \ifnum\panel=0
    \foreach \i in {.5,1.5,2.5}{\node[black!60] at (\j,\i) {$0$};}
  \fi
  \ifnum\panel=1
    \foreach \i in {.5,1.5,2.5}{\node at (\j,\i) {$a$};}
  \fi
  \ifnum\panel=2
    \node[pine] at (\j,2.5) {$2r$};
    \node[black!60] at (\j,1.5) {$0$};
    \node[pine] at (\j,.5) {$2r$};
  \fi
}
\foreach \i/\name in {2.5/x,1.5/y,.5/x'}{\node[left] at (0,\i) {$\name$};}
\draw[ink,very thick] (0,2) rectangle (1,3) (1,1) rectangle (2,2);
\ifnum\panel=0 \node at (1.5,-.85) {$f$ proposes}; \fi
\ifnum\panel=1 \node at (1.5,-.85) {no proposal}; \fi
\ifnum\panel=2 \node at (1.5,-.85) {$I=\{x,x'\}$}; \fi
\end{scope}}
\end{tikzpicture}
\caption{A trial at $f=(z,u_0)$, with $xy\in E(H)$ and $uv\in E(G)$, and its
multipliers on the weights in its rectangle, all below the upper bound $K$ on the weights.
Here $a=1/(1-p)$ when we divide by the probabilities of surviving, and
$\Pr[x\in I]=\Pr[x'\in I]=1/r$. The outlined entries $(x,u)$ and $(y,v)$ are incompatible.
If $f$ does not propose, this division multiplies their product by $a^2$, while every independent set
$I$ multiplies it by $0$, as $I$ cannot contain both $x$ and $y$.}\label{fig:round}
\end{figure}

With $m$ remaining vertices in each graph, we choose a doubly stochastic matrix $Q$ on the
remaining entries with $Q_x(u)=0$ at entries incompatible with the partial packing. If the
weights are well spread out, we can also require $Q_x(u)\leq2w_x(u)/m$, as we explain
below. For an entry $f=(x,u)$, we write $w_f=w_x(u)$ and $Q_f=Q_x(u)$.
The remaining entries incompatible with an entry $f=(z,u_0)$, which are the remaining entries of $N_H(z)\times N_G(u_0)$, form the \emph{rectangle} of $f$.
For a small $\theta$, a round has three steps.
\begin{enumerate}[(R1),leftmargin=*,topsep=1.2ex,itemsep=.6ex,parsep=0pt]
\item An independent~\emph{trial} at each entry $f$ \emph{proposes} $f$ with probability $\theta Q_f$, so each line receives $\theta$ proposals in expectation.
\item A proposal at $f=(z,u_0)$ sets the weights in the rectangle of $f$ to zero, and the trials raise other weights, as described below.
\item We choose an outcome in which no two proposals conflict, place all proposed entries and delete their rows and columns.
\end{enumerate}
As we place every proposed entry rather than discard conflicting ones, step~(R2) treats every proposal as placed.
Unlike in the map above, the probability $\theta Q_f$ of proposing $f$ need not be proportional to $w_f$, but it is at most $2\theta w_f/m$.

As proposals set weights to zero, we must raise other weights to keep the expected line sums. The simplest way to do so divides each weight that survives the proposals by its probability of surviving. In other words, each trial at $f$ that does not propose $f$ multiplies the weights in its rectangle by $1/(1-p)$, where $p=\theta Q_f$. This keeps the expectation of every weight, but it can increase the expected edge sums.

To see this, let $H$ and $G$ be disjoint unions of cliques $K_{\de(H)+1}$ and $K_{\de(G)+1}$, respectively, with $\de(H)>r$. Then $H$ does not satisfy the condition of Theorem~\ref{thm:local}. Let $Q_f=1/n$ for all $f$ in the first round, so that this rule raises all surviving weights by the same factor.
Apart from a few trials, two incompatible entries $(x,u)$ and $(y,v)$ lie in the rectangles of the same $(\de(H)-1)(\de(G)-1)\approx\rho n$ trials. Such a trial multiplies the product of their weights by $0$ or $1/(1-p)^2$, with expectation $1/(1-p)\approx 1+p$ (Figure~\ref{fig:round}). So for large degrees, to first order in $\theta$, the expected edge sums grow by a factor of about $1+\theta\rho$, while independent deletion of lines gives the edge sums an extra factor $1-\theta$ compared with the line sums.
Relative to the line sums, the edge sums change by about
\[
    (1+\theta\rho)(1-\theta)\approx1+(\rho-1)\theta,
\]
which is larger than $1$ for $\rho>1$. The reason is that two incompatible entries lie in
almost the same rectangles: they mostly vanish together, and when they survive, both are raised. For $\rho\leq1-\de_0^{-1/100}$ and sufficiently large $\de_0$, this simpler rule already suffices, and we use it in Section~\ref{sec:bec} to prove Theorem~\ref{thm:bec}.

To remove this increase, we use an idea of Johansson~\cite{Joh}, as described in~\cite{BGG}. With
probability $p$ the trial at $f=(z,u_0)$ proposes $f$, and with probability $p$ it instead
does the following.
\begin{enumerate}[label=(I\arabic*),leftmargin=*,topsep=1.2ex,itemsep=.6ex,parsep=0pt]
\item Draw a random independent set $I$ in $N_H(z)$, from a distribution under which $I$ contains every vertex of $N_H(z)$ with positive probability.
\item In the rectangle, multiply the weights in each row $y$ of $I$ by $2/\Pr[y\in I]$ and
set the other weights to zero.
\end{enumerate}
Otherwise it does nothing. A weight in a row $y$ of the rectangle then keeps its expectation, as
\[
 p\cdot0+p\Pr[y\in I]\cdot\frac2{\Pr[y\in I]}+(1-2p)\cdot1=1.
\]
Two incompatible entries in the rectangle have adjacent rows, which $I$ cannot both
contain (Figure~\ref{fig:round}). So the trial multiplies the product of their weights by
$0$ unless it does nothing, and the expectation of the product by $1-2p$. If only one of
them lies in the rectangle, the expectation of the product does not change. Hence, for
any such distribution of $I$, the expected edge sums do not increase before deletion,
and under independent deletion they decrease faster than the line sums.

Expectations alone do not suffice. If $\Pr[y\in I]$ is small, a trial that draws $I$ usually sets
the weights in the row $y$ of its rectangle to zero and occasionally multiplies them by a
large factor, so the sums need
not be close to their expectations in any outcome. To keep them close, we need an upper bound $K$ on the weights (a small power of $\de_0$), and a weight that reaches $K$ is lost from
the line sums, as we explain below. With multipliers of size $\mu$, a weight reaches $K$ after about
$\log K/\log\mu$ multiplications, while a typical weight is changed by $O(\rho)$ trials
over all rounds. So $\log K/\log\mu$ must be much larger than $\rho$, that is, the
multipliers must be small, and this is where the fractional chromatic number enters. For example, if $N_H(z)$ is a clique, as in the union of cliques above,
then $I$ has at most one vertex, and some multiplier is at least $2\de(H)$. In general,
the largest possible value of $\min_y\Pr[y\in I]$ is $1/\col(H[N_H(z)])$. As
$\col(H[N_H(z)])\leq r$, we can take $I$ to contain each vertex of $N_H(z)$ with
probability exactly $1/r$, so that every multiplier is $2r$ and a weight starting from one reaches $K$ after
\[
 k=\log_{2r}K=\Theta\Bigl(\frac{\log\de_0}{\log r}\Bigr)
\]
multiplications. This is where the logarithmic factor in
Theorem~\ref{thm:local} comes from.

A weight that reaches $K$ no longer changes. In particular, it is not set to zero when
its entry becomes incompatible with the partial packing, so we do not propose such an entry in later rounds.
For our analysis, we want to decrease the contribution of large weights gradually over
the rounds. So the line sums and $Q$ use the \emph{discounted} weights,
lowered by a factor $1-\ell/k$ after $\ell$ multiplications by $2r$.
As a typical weight is changed by $O(\rho)$ trials over all rounds, this discount is small when $k$ is much larger than $\rho$, which the bound $\de(H)\de(G)\leq cnL(\de_0)$ in Theorem~\ref{thm:local} ensures for small $c$, and the faster decrease of the edge sums under deletion compensates for it.

Our analysis also requires the weights to be well spread out, so that we can choose $Q$.
By max-flow min-cut, this needs a Hall-type condition. So we keep the total weight in every large box $R\times C$ close to $|R||C|$, its value at unit weights. Using the local lemma, we choose an outcome of each round that gives the better weights described above, still well spread out.

Finally, after a predetermined number of rounds, the remaining graphs have such small maximum degrees that, for any bijection between their vertex sets, the entries incompatible with an entry of the bijection carry little of the discounted weight on each line.
Then the large line sums and the spread of the weights let us remove the conflicts among the entries of a bijection and between them and the partial packing, by rotating the images of four pairwise nonadjacent vertices at a time.

For Theorem~\ref{thm:sharp} with $\de(H)\leq\de(G)<n/2$, we construct $G$ and
$H$ with at most $r$ colors. For $G$, we put $n$ vertices into the cells of a square grid,
colored so that each color appears equally often on every row and column, and join
vertices of different colors in a common row or column. For $H$, we color $n$ vertices in nearly equal classes, cut an initial part of each of $\Theta(\rho)$ independent random orderings of them into bins of $\Theta(n/\de(G))$ consecutive vertices, and join vertices of different colors in a common bin.
Adding edges gives the desired maximum degrees. A union bound over the cells of the images shows that with positive probability $H$ and $G$ do not pack if $\rho$ is a large constant times $L(n/\de(G))$.

\section{Placing vertices in rounds}\label{sec:round}

To prove Theorem~\ref{thm:local}, we give bounds that we can preserve
for one round and that suffice to finish the packing after the last
round. We then show how to choose the proposal probabilities from these
bounds and give the steps of a round.

Let $H,G,r$ be as in Theorem~\ref{thm:local}. Packing is symmetric, so we may
assume $\de(H)\leq\de(G)$, and then $\de_0=\de(H)$. We fix $J\in\{H,G\}$ with
$\col(J[N_J(z)])\leq r$ for every $z\in V(J)$. By the inequality $\de(H)\de(G)\leq cnL(\de_0)$ assumed in Theorem~\ref{thm:local}, we have $\rho = \de(H) \de(G)/n \leq cL(\de_0)$, and by the Sauer--Spencer
theorem~\cite{SS}, we may assume $\rho\geq1/2$.
Taking $c>0$ sufficiently small gives
\begin{equation}\label{eqn:lowerbdd_lde}
 L(\de_0)\geq\frac{\rho}{c}\geq\frac{1}{2c}>1,
\end{equation}
so $L(\de_0)=\log\de_0/\log r$ and $\de_0$ is sufficiently large. In particular, $\rho\leq c\log\de_0/\log r\leq\log\de_0$.
In Sections~\ref{sec:round}--\ref{sec:finish} and~\ref{sec:bec}
all asymptotic estimates
are as $\de_0\to\infty$, uniformly in the other parameters.

We fix the constants
\begin{equation}\label{eq:constants}
\begin{gathered}
 M=2\de_0^{1/100},\qquad \theta=M^{-40},\qquad
 \sigma=M^{-50},\qquad \gamma=M^{-70},\\
 t_j=(1-\theta)^j,\qquad T=\min\{j:t_j\leq M^{-2}\},\qquad
 k=\lfloor\log_{2r}M\rfloor,\qquad K=(2r)^k\leq M.
\end{gathered}
\end{equation}

In particular, for large $\de_0$ we have $\de_0^{-1}<\gamma<\sigma<\theta<M^{-1}$, and the ratio of any two consecutive terms of this chain is at most $M^{-10}$.

Roughly a proportion $\theta$ of the remaining vertices is placed in each of $T$
rounds, leaving about $t_jn$ vertices after $j$ rounds. Weights stay at
most $K\leq M$, while $\sigma$ and $\gamma$ bound the per-round errors
in~\eqref{eq:size}--\eqref{eq:rect}.

After $j$ rounds, we have a partial packing.
A vertex of $H$ outside the domain of the
partial packing, or a vertex of $G$ outside its image, is \emph{remaining}. A line is remaining if its vertex is, and an entry is remaining if its row and its column are.

Let $X$ and $U$ be the sets of remaining vertices of $H$ and $G$ respectively, so that $X\times U$ is the set of remaining entries, which we call the~\emph{remaining set}.
Let $m=|X|=|U|$, and let $t=t_j$.
Adjacency of rows and columns refers to $H$ and $G$, respectively.
Write $N_X(x)=N_H(x)\cap X$ and $N_U(u)=N_G(u)\cap U$.
The weights $w_x(u)$ on $X\times U$ belong to
\[
 \{0\}\cup\{(2r)^\ell:\ell=0,1,\ldots,k\}.
\]
We discount them by
\[
 \Phi(0)=0,\qquad \Phi\bigl((2r)^\ell\bigr)=(2r)^\ell\Bigl(1-\frac\ell k\Bigr),
\]
so $\Phi(\omega)>0$ exactly when $0<\omega<K$. We call $\Phi(w_x(u))$ the
\emph{discounted weight} of $(x,u)$ and apply $\Phi$ to matrices entrywise.

For each remaining line $i$, let $L_i$ be the sum of the discounted weights on
the line $i$ divided by $n$, and for each edge $xy$ of $H[X]$ and each edge
$uv$ of $G[U]$, define
\begin{equation}\label{eq:edges}
 L_i=\frac1n\sum_{e\in i}\Phi(w_e),\qquad
 E_{xy}=\frac1{\de(G)n}\sum_{(u,v)} w_x(u)w_y(v),\qquad
 E_{uv}=\frac1{\de_0n}\sum_{(x,y)} w_x(u)w_y(v),
\end{equation}
where the second sum runs over the ordered pairs $(u,v)$ with $uv\in E(G[U])$
and the third over the ordered pairs $(x,y)$ with $xy\in E(H[X])$.
We call the $L_i$ \emph{line sums} and the $E_{xy},E_{uv}$ \emph{edge sums}.
Unlike the line sums, the edge sums use the undiscounted weights, including
those equal to $K$. For each remaining line $i$, set
\[
 E_i=\max_h E_{ih},
\]
where the maximum runs over all remaining lines $h$ adjacent to $i$, with
$E_i=0$ if there are none.

We bound $L_i-E_i/16$ from below for each remaining line $i$. In a round, the
expectation of $L_i$ before deletion can decrease, and we bound this decrease
by $\theta E_i/16$. Meanwhile, the expectation of an edge sum does not increase before
deletion, and deletion multiplies each remaining edge sum by about
$(1-\theta)^2$ but each line sum only by about $1-\theta$. Hence $E_i$ is
multiplied by at most about $(1-\theta)^2$, and this faster decrease
compensates for the loss in $L_i$.

For a matrix $D$ on $X\times U$ and $R\subseteq X$, $C\subseteq U$, we write $D(R,C)=\sum_{x\in R,\,u\in C}D_x(u)$.
We want the weights to stay spread out over every large box $R\times C$, so
that $w(R,C)$ stays close to $|R||C|$. We cannot measure this by the average of
$(w_x(u)-1)^2$, because individual weights move far from $1$ over the rounds.
Instead, for a matrix $D$ on $X\times U$, we use the fourth-order sum
\begin{equation}\label{eq:B}
 \mathcal B(D)=\frac1{n^4}\sum_{x,y\in X}\sum_{u,v\in U}D_x(u)D_x(v)D_y(u)D_y(v)
 =\frac1{n^4}\sum_{x,y\in X}\Bigl(\sum_{u\in U}D_x(u)D_y(u)\Bigr)^2,
\end{equation}
and, grouping the same terms by pairs of columns,
\begin{equation}\label{eq:Bcol}
 \mathcal B(D)=\frac1{n^4}\sum_{u,v\in U}\Bigl(\sum_{x\in X}D_x(u)D_x(v)\Bigr)^2.
\end{equation}
Almost every term of $\mathcal B(w-1)$ multiplies four different entries, whose
changes in a round are nearly independent. Since each weight keeps its
expectation, the expectation of such a product barely changes, so
$\mathcal B(w-1)$ stays close to $0$. At the same time, the expressions~\eqref{eq:B} and~\eqref{eq:Bcol} of $\mathcal B(D)$ as sums of squares show that deleting rows or columns cannot increase $\mathcal B(D)$, and they let us bound $D(R,C)$ by the Cauchy--Schwarz inequality below.

For $0\leq j\leq T$, we say that a partial packing and a weight matrix $w$ on
its remaining set $X\times U$ form a \emph{$j$-good state} if the following
hold, where $m=|X|=|U|$ and $t=t_j$.
\begin{enumerate}[(i),leftmargin=*,nosep]
\item The weights lie in $\{0\}\cup\{(2r)^\ell:\ell=0,1,\ldots,k\}$.
\item Each entry with positive discounted weight is compatible with the partial
packing.
\item The sizes and degrees satisfy
\begin{equation}\label{eq:size}
 \left|\frac{m}{n}-t\right|\leq j\sigma,\qquad
 \de(H[X])\leq(t+j\sigma)\de_0,\qquad \de(G[U])\leq(t+j\sigma)\de(G).
\end{equation}
\item Every remaining line $i$ satisfies
\begin{equation}\label{eq:lines}
 L_i-\frac{E_i}{16}\geq\frac{15t}{16}-j\sigma.
\end{equation}
\item The matrix $w-1$ with the entries $w_x(u)-1$ satisfies
\begin{equation}\label{eq:rect}
 \mathcal B(w-1)\leq j\gamma.
\end{equation}
\end{enumerate}

Theorem~\ref{thm:local} follows from the following two lemmas.

\begin{lemma}\label{lem:round}
Let $0\leq j<T$. From any $j$-good state, we can extend the
partial packing and choose weights to obtain a $(j+1)$-good state.
\end{lemma}

\begin{lemma}\label{lem:finish}
The partial packing in any $T$-good state extends to a
packing of $H$ and $G$.
\end{lemma}

\begin{proof}[Proof of Theorem~\ref{thm:local}]
The empty packing with all weights one is a $0$-good state.
Indeed, $L_i=1$, $\mathcal B(0)=0$ and $E_{ih}\leq1$ since $H$ and $G$
have at most $\de_0n$ and $\de(G)n$ ordered edges, respectively.
By applying Lemma~\ref{lem:round} $T$ times, we obtain a $T$-good state,
and its partial packing extends to a packing by Lemma~\ref{lem:finish}.
\end{proof}

We prove Lemma~\ref{lem:round} in Sections~\ref{sec:repeat} and~\ref{sec:conc},
and Lemma~\ref{lem:finish} in Section~\ref{sec:finish}. For both, we use
the following consequences of a $j$-good state for $0\leq j\leq T$.
\begin{equation}\label{eq:cons}
 \frac{tn}2\leq m\leq 2tn,\quad
 \de(H[X])\leq\frac{2m\de_0}n,\quad \de(G[U])\leq\frac{2m\de(G)}n,\quad
 nL_i\geq\frac{7m}8 .
\end{equation}
Indeed, by the minimality of $T$ we have $M^{-2}<t_{T-1}\leq e^{-\theta(T-1)}$, so
\begin{equation}\label{eq:room}
 t_T\geq \frac{M^{-2}}{2}\qquad\text{and}\qquad T=O(M^{40}\log M).
\end{equation}
As $t\geq t_T$ and $\sigma=M^{-50}$, we obtain
\[
 \frac{j\sigma}{t}\leq2M^2T\sigma=o(M^{-4}),
\]
so
$m=(1+o(M^{-4}))tn$ by~\eqref{eq:size}. This gives the first three
bounds, as
\[
 (t+j\sigma)n=(1+o(M^{-4}))tn\leq2m,
\]
and, by~\eqref{eq:lines} and this bound on $m$,
\[
 nL_i\geq(15/16-o(1))tn\geq\frac{7m}{8}.
\]

First we bound the weight in a box $R \times C$.
In a $j$-good state with $j\leq T$, for $R\subseteq X$ and
$C\subseteq U$ with $|R|\geq m/(2M)$, we have
\begin{equation}\label{eq:spread}
 w(R,C)\leq|R|\Bigl(|C|+\frac m{8M}\Bigr).
\end{equation}
The same holds with the roles of rows and columns exchanged, that is, $w(R,C)\leq|C|(|R|+m/(8M))$ if $|C|\geq m/(2M)$. We call this bound the transpose of~\eqref{eq:spread}. Indeed, let $D=w-1$. Then
\[
 D(R,C)^2\leq|R|\sum_{x\in X}\Bigl(\sum_{u\in C}D_x(u)\Bigr)^2
 =|R|\sum_{u,v\in C}\sum_{x\in X}D_x(u)D_x(v)
 \leq|R||C|\,n^2\mathcal B(D)^{1/2}\leq m^2n^2(T\gamma)^{1/2}.
\]
Here the first inequality applies the Cauchy--Schwarz inequality over $x\in R$
and extends the sum to $X$, the second applies it over $(u,v)\in C^2$ with the
form~\eqref{eq:Bcol} of $\mathcal B$, and the last uses~\eqref{eq:rect}.
As $n\leq2m/t\leq4M^2m$ by~\eqref{eq:cons}
and~\eqref{eq:room},
\[
 |D(R,C)|\leq4M^2m^2(T\gamma)^{1/4}=o(m^2/M^4),
\]
as $T\gamma=O(M^{-30}\log M)$. This bound on $|D(R,C)|$, which holds for all $R$ and $C$, is at most $m|R|/(8M)$ if $|R|\geq m/(2M)$ and at most $m|C|/(8M)$ if $|C|\geq m/(2M)$. As $w(R,C)=|R||C|+D(R,C)$, this proves~\eqref{eq:spread} and its transpose. Since $\Phi(w)\leq w$, both also hold with $\Phi(w)$ in place of $w$.

We use this upper bound and the lower bounds on the line sums to choose a
doubly stochastic matrix $Q$ by the following lemma.

\begin{lemma}\label{lem:balance}
Let $|X|=|U|=m\geq1$, $M\geq1$ and $1/(8M)\leq\eta<1/4$. Let $w$ be a matrix on
$X\times U$ with entries in $[0,M]$ such that the following hold.
\begin{enumerate}[(i),leftmargin=*,nosep]
\item For all $R\subseteq X$ and $C\subseteq U$ with $|R|\geq m/(2M)$,
\[
 w(R,C)\leq|R|(|C|+m/(8M)),
\]
and the same holds for the transpose of $w$.
\item Each line has weight at least $(1-\eta)m$ in $w$.
\end{enumerate}
Then there is a
doubly stochastic matrix $Q$ on $X\times U$ with
\[
 Q_x(u)\leq\frac{w_x(u)}{(1-4\eta)m} .
\]
\end{lemma}

\begin{proof}
Take the network with unit capacities from a source to the rows and from the
columns to a sink, and capacity $w_x(u)/((1-4\eta)m)$ from $x$ to $u$. A flow of
value $m$ gives $Q$. For $X_1\subseteq X$ and $U_1\subseteq U$, the cut
whose source side consists of the source, the rows in $X_1$ and the columns outside $U_1$ contains $m-|X_1|$ edges from the source,
$m-|U_1|$ edges to the sink and the edges from $X_1$ to $U_1$, so its capacity is
\[
 m-h+\frac{w(X_1,U_1)}{(1-4\eta)m},
\]
where $h=|X_1|+|U_1|-m$. By max-flow min-cut it
suffices to show $w(X_1,U_1)\geq(1-4\eta)mh$ whenever $h>0$.
Transposing if necessary, we may assume $b=|X_1|\leq|U_1|$. The set
$C=U\setminus U_1$ has $|C|=b-h<b$ and $|C|\leq m-b$, so $|C|\leq m/2$.
We show that
\[
 w(X_1,C)\leq m\min\{b/2,|C|\}+\eta mb.
\]
If $b\geq m/(2M)$, then the hypothesis~(i) and $\eta\geq1/(8M)$ give
$w(X_1,C)\leq b|C|+\eta mb$, and $b|C|\leq m\min\{b/2,|C|\}$ as $|C|\leq m/2$
and $b\leq m$. Otherwise
\[
 w(X_1,C)\leq Mb|C|\leq\frac{m|C|}{2}\leq m\min\{b/2,|C|\}
\]
as $|C|<b$. By~(ii), the rows of $X_1$ have weight at least $(1-\eta)mb$.
We subtract the bound on $w(X_1,C)$ from this weight and use
$b-\min\{b/2,|C|\}=\max\{b/2,h\}$ to obtain
\[
 \frac{w(X_1,U_1)}m\geq\max\{b/2,h\}-2\eta b\geq(1-4\eta)h,
\]
since $b\leq2\max\{b/2,h\}$.
\end{proof}

We now introduce the terminology for a round and describe how one round
proceeds from a $j$-good state with $j<T$. By~\eqref{eq:cons},~\eqref{eq:spread} and its transpose, we can apply Lemma~\ref{lem:balance} with $\Phi(w)$ in
place of $w$ and $\eta=1/8$, and we obtain $Q$ with
\[
 Q_x(u)\leq \frac{2\Phi(w_x(u))}{m}\leq \frac{2w_x(u)}{m}.
\]
Write $f\perp e$ if
$e,f$ are incompatible. The \emph{rectangle} of $f=(z,u_0)$ is
$N_X(z)\times N_U(u_0)$, the set of entries $e\perp f$ in $X\times U$.
Two entries \emph{conflict} if they share a line or are incompatible.

For a matrix $Q$ on $X\times U$ with nonnegative entries,~\emph{trials for $Q$} are independent random experiments with finitely many outcomes, one for each entry $f$ with $Q_f>0$,
such that the trial $f$ proposes $f$ with probability $p_f=\theta Q_f$ and is~\emph{inactive}, a fixed outcome, with probability at least $1-2p_f$.
A trial that is not inactive is~\emph{active}. An entry $f$ with $Q_f=0$ has no trial and is never proposed, and we set $p_f=0$.
A trial may have further outcomes. In step~(R1) below, a trial may also draw an independent set, while in Section~\ref{sec:bec} it has no further outcome.

In each neighborhood $N_J(z)$, we fix a distribution on independent sets containing each vertex with probability exactly $1/r$, so that every positive weight stays a power of $2r$, as the definition of $\Phi$ requires.
Since $\col(J[N_J(z)])\leq r$, some distribution has inclusion probabilities at least $1/r$, and we thin it by keeping each chosen vertex independently with probability $1/r$ divided by its inclusion probability.

\parhead{One round.}
A round proceeds in the following three steps, which make the steps (R1)--(R3) of Section~\ref{sec:outline} precise.
\begin{enumerate}[(R1),leftmargin=*,topsep=1.2ex,itemsep=.6ex,parsep=0pt]
\item Make trials for $Q$ in which the trial $f=(z,u_0)$ proposes $f$ with
probability $p_f$, draws $I_f$ with probability $p_f$, and is inactive otherwise.
Here $I_f$ comes from the fixed distribution in $N_H(z)$ if $J=H$ and in
$N_G(u_0)$ if $J=G$.
\item Starting from $w$, apply the trials one at a time in a fixed order. The trial $f$ multiplies the current weight of each entry $(x,u)$ of its rectangle, if this weight is below $K$, by
\[
 \begin{cases}
  0 & \text{if $f$ proposes},\\
  2r\,\ind[x\in I_f] & \text{if $f$ draws $I_f$ and $J=H$},\\
  2r\,\ind[u\in I_f] & \text{if $f$ draws $I_f$ and $J=G$},\\
  1 & \text{if $f$ is inactive}.
 \end{cases}
\]
Let $\wh w$ be the result.
\item If no two proposals conflict, add the proposed entries to the partial
packing, delete their lines, and let $w'$ be $\wh w$ on the new remaining set
$X'\times U'$.
\end{enumerate}
This way of changing the weights follows an idea of Johansson~\cite{Joh}, as
described in~\cite{BGG}. 
We apply the trials one at a time, rather than all at once, so that a weight that becomes $0$ or $K$ is not changed by later trials. Thus no weight exceeds $K$, and all weights stay in $\{0\}\cup\{(2r)^\ell:\ell=0,1,\ldots,k\}$.
Applying the trials one at a time also lets us track the expectations of weights and products trial by trial. An entry $e$ lies in the rectangle of $f$ exactly when $f\perp e$, and whether it is multiplied depends only on its own weight, so $\wh w_e$ depends only on the trials $f\perp e$.

When no two proposals conflict, they extend the partial packing, and each entry
with positive discounted weight in $w'$ is compatible with the new partial packing. Indeed,
$Q_f>0$ implies $\Phi(w_f)>0$, so $f$ is compatible with the partial
packing. After a proposal, each entry of its rectangle has
weight zero or $K$ and keeps it to the end of the round. Thus if
$\Phi(w'_e)>0$, then $e$ is compatible with every proposal. Also
$\Phi(w_e)>0$ as weights $0$ and $K$ do not change, so $e$ is compatible with
the partial packing at the start of the round.

\section{Repeating the round}\label{sec:repeat}

In this section we prove Lemma~\ref{lem:round}, deferring the proof of
Lemma~\ref{lem:outcome} below to Section~\ref{sec:conc}. Lemma~\ref{lem:outcome}
gives an outcome in which no two proposals conflict, the bounds~\eqref{eq:size}
and~\eqref{eq:rect} carry over to the next round,
and every line sum or edge sum after deletion is $1-\theta$ or $(1-\theta)^2$
times its expectation before deletion, respectively, up to $o(\sigma)$. These are the factors
for deleting each line independently with probability~$\theta$, since a term of
a line sum has one summation index and a term of an edge sum has two. We state
the lemma for general random weights $\wh w$ and a general function $\Phi$, as
Section~\ref{sec:bec} uses it with a different $\wh w$ and a different $\Phi$. The proof of Lemma~\ref{lem:round}
then reduces to computing the expectations before deletion for the round of
Section~\ref{sec:round} and combining them with Lemma~\ref{lem:outcome} to
preserve~\eqref{eq:lines}.

Before stating Lemma~\ref{lem:outcome}, we fix the setting for this section and
Section~\ref{sec:conc}. Let $H$ and $G$ be graphs on $n$ vertices with
$\de(H)\leq\de(G)$, where $\de_0=\de(H)$ is sufficiently large and
$1/2\leq\rho\leq\log\de_0$, and let $M,\theta,\sigma,\gamma,t_j,T$ be as
in~\eqref{eq:constants}. Given trials for $Q$ and a random matrix $\wh w$, we
delete the rows and columns of the proposals and let $w'$ be $\wh w$ on the
remaining set $X'\times U'$. For a line sum or an edge sum $S$, we write
$\wh S$ and $S'$ for $S$ computed with $\wh w$ on $X\times U$ and with $w'$ on
$X'\times U'$, respectively.

\begin{lemma}\label{lem:outcome}
Let $0\leq j<T$ and $t=t_j$, and suppose that the following hold.
\begin{enumerate}[(i),leftmargin=*,nosep]
\item The sets $X\subseteq V(H)$ and $U\subseteq V(G)$ satisfy~\eqref{eq:size} with
$m=|X|=|U|$.
\item The matrices $w$ and $Q$ on $X\times U$ satisfy $0\leq w_e\leq M$ and
$Q_f\leq2M/m$, and $Q$ is doubly stochastic.
\item Given trials for $Q$, the random matrix $\wh w$ on $X\times U$ has entries
$\wh w_e\in[0,M]$ with expectation $w_e$, and $\wh w_e$ depends only on the trials $f\perp e$.
\item $L_i=n^{-1}\sum_{e\in i}\Phi(w_e)$ for a fixed function $\Phi$ into $[0,M]$
that is defined at the entries of $w$ and $\wh w$.
\end{enumerate}
Then in some outcome no two proposals conflict and the following hold.
\begin{enumerate}[(a),leftmargin=*,nosep]
\item The sets $X',U'$ satisfy~\eqref{eq:size} with $|X'|$, $t_{j+1}$ and $j+1$
in place of $m$, $t$ and $j$.
\item $\mathcal B(w'-1)\leq\mathcal B(w-1)+\gamma$.
\item For every line sum ($q=1$) and every edge sum ($q=2$) $S$ whose lines remain,
\begin{equation}\label{eq:claim}
 S'=(1-\theta)^q\E[\wh S]+o(\sigma).
\end{equation}
\end{enumerate}
\end{lemma}

\begin{proof}[Proof of Lemma~\ref{lem:round}]
Take a $j$-good state with $j<T$. We use the round of
Section~\ref{sec:round}.

We first show that, before deletion, each weight keeps its expectation, that the expectation of each edge sum
does not increase and that the expectation of each line sum $L_i$ decreases by at most $\theta E_i/16$.
Consider a trial $f$ and condition on the preceding trials. Let $\omega$ be
the current weight of an entry $e$ in its rectangle, with $0<\omega<K$.
It remains $\omega$ if $f$ is inactive, becomes $2r\omega$ with probability $p_f/r$
and is zero otherwise. Its conditional expectation is
$(1-2p_f)\omega+2p_f\omega=\omega$.
Since $\Phi(2r\omega)=2r(\Phi(\omega)-\omega/k)$, the conditional expectation of the
new discounted weight is
\[
 (1-2p_f)\Phi(\omega)+2p_f(\Phi(\omega)-\omega/k)=\Phi(\omega)-\frac{2p_f\omega}{k}.
\]
Weights $0$ and $K$ do not change.

Next we show that the trial does not increase the conditional expectation of the product of
the weights of two incompatible entries.
Consider two incompatible entries in the rectangle with current weights
in $(0,K)$. The product of their multipliers vanishes unless $f$ is
inactive, since $I_f$ cannot contain both adjacent rows if $J=H$ or both adjacent
columns if $J=G$. So this product has expectation $1-2p_f$. For any other incompatible
pair, one of the two entries lies outside the rectangle or has weight zero
or $K$, so its weight is fixed during the trial and the conditional expectation of
the product equals the current product. Taking expectations trial by trial gives
\[
        \E[\wh w_e]=w_e,\qquad
        \E[\wh w_e\wh w_{e'}]\leq w_ew_{e'}\quad(e\perp e').
\]
Summing the second bound over the terms of~\eqref{eq:edges}, we obtain
$\E[\wh E_{ih}]\leq E_{ih}$ for all adjacent lines $i,h$.

The expected loss in the discounted weight of $e$ at a trial $f\perp e$
is at most $2p_fw_e/k$, since the conditional loss is at most $2p_f\omega/k$
for every current weight $\omega$ of $e$, and $\omega$ has expectation $w_e$.
No other trial affects $e$. Thus
\[
 \E[\Phi(\wh w_e)]\geq\Phi(w_e)-\frac{2\theta}k\,w_e\sum_{f\perp e}Q_f .
\]
Summing over entries $e$ on a line $i$ and using $Q_f\leq2w_f/m$ gives
\begin{equation}\label{eq:line-means}
 L_i-\E[\wh L_i]\leq\frac{4\theta}{kmn}\sum_{e\in i}\sum_{f\perp e}w_ew_f
 \leq\frac{8\theta\rho}k E_i\leq\frac{\theta E_i}{16}.
\end{equation}
Indeed, grouping $f$ by its line parallel to $i$ gives, by~\eqref{eq:edges},
\[
  \sum_{e\in i}\sum_{f\perp e} w_ew_f=
  \begin{cases}
    \de(G)n\sum_{z\in N_X(x)} E_{xz} &\text{if }i\text{ is a row }x,\\[2pt]
    \de_0n\sum_{v\in N_U(u)} E_{uv} &\text{if }i\text{ is a column }u.
  \end{cases}
\]
By~\eqref{eq:cons}, the sums over $z$ and over $v$ have at most $2m\de_0/n$ and
$2m\de(G)/n$ terms, respectively, each at most $E_i$. So the double sum is at most
\[
 \de(G)n\cdot\frac{2m\de_0}n\cdot E_i=2\rho mnE_i\qquad\text{or}\qquad
 \de_0n\cdot\frac{2m\de(G)}n\cdot E_i=2\rho mnE_i .
\]
The last step of~\eqref{eq:line-means} uses $k\geq128\rho$. Indeed, as
$\log M\geq(\log\de_0)/100$, $\log(2r)\leq2\log r$ and $\log\de_0/\log r\geq\rho/c$,
\[
 k\geq\frac{\log M}{\log(2r)}-1\geq\frac{\log\de_0}{200\log r}-1\geq\frac{\rho}{200c}-1\geq128\rho,
\]
where the last two inequalities hold by~\eqref{eqn:lowerbdd_lde} and for small enough $c$, respectively, as $\rho\geq1/2$.

Next we check the hypotheses of Lemma~\ref{lem:outcome}.
We have $Q_f\leq2w_f/m\leq2M/m$, and $\wh w_e\in[0,K]$ depends only on the
trials $f\perp e$ and has expectation $w_e$. By Lemma~\ref{lem:outcome}, we can add
the proposed entries to the partial packing and obtain~\eqref{eq:size} and~\eqref{eq:rect} for the next
round, as well as~\eqref{eq:claim}. As shown in Section~\ref{sec:round} after the steps (R1)--(R3) of the round,
the new weights lie in $\{0\}\cup\{(2r)^\ell:\ell=0,1,\ldots,k\}$
and each entry
with positive discounted weight is compatible with the new partial packing.

It remains to prove~\eqref{eq:lines} for the next round.
For each remaining line $i$, let $E_i'$ be $E_i$ computed with $w'$ on
$X'\times U'$. By~\eqref{eq:line-means} and~\eqref{eq:claim},
\[
 L_i'\geq(1-\theta)(L_i-\theta E_i/16)-o(\sigma)
 \qquad\text{and}\qquad E_i'\leq(1-\theta)^2E_i+o(\sigma).
\]
For the second bound, we use $\E[\wh E_{ih}]\leq E_{ih}$ and take the
maximum over the remaining lines $h$ adjacent to $i$. As $(1-\theta)\theta+(1-\theta)^2=1-\theta$, \eqref{eq:lines} gives
\[
 L_i'-\frac{E_i'}{16}\geq(1-\theta)L_i-\bigl((1-\theta)\theta+(1-\theta)^2\bigr)\frac{E_i}{16}-o(\sigma)
 =(1-\theta)\Bigl(L_i-\frac{E_i}{16}\Bigr)-o(\sigma)\geq\frac{15t_{j+1}}{16}-(j+1)\sigma .
\]
Thus the new state is $(j+1)$-good.
\end{proof}

\section{Choosing an outcome of the round}\label{sec:conc}

To prove Lemma~\ref{lem:outcome}, we use the Lov\'asz local lemma (see~\cite{AS}) to avoid proposals of conflicting entries and large deviations in the sizes, degrees, line sums and edge sums.
For $\mathcal B$, we bound the expectation of each product of four entries
conditional on avoiding these events.
Lemma~\ref{lem:dev} below bounds the probability of a large deviation, and Section~\ref{sec:devs} applies it to the sizes, degrees and sums.
Section~\ref{sec:lll} checks the condition of the local lemma, Section~\ref{sec:boundB} bounds $\mathcal B$, and Section~\ref{sec:outcome-proof} completes the proof.

Lemma~\ref{lem:outcome} does not assume a $j$-good state, but the size and degree bounds
in~\eqref{eq:cons} follow from~\eqref{eq:size} and~\eqref{eq:room}, and we use them below.
Since $\wh w_e$ depends only on trials $f\perp e$, making a trial $f$ inactive affects only the entries of $\wh w$ in its rectangle. Recall from the setting fixed before Lemma~\ref{lem:outcome} that $\rho\leq\log\de_0$.
We also use that $\log\de_0\leq M$ for large $\de_0$, as $\log\de_0=100\log(M/2)$.

We apply the following bound with $b=\de_0$ to quantities determined by the
trials in at most $2\de_0$ rows, such as $\wh E_{xy}$, with $b=\de(G)$ to those
determined by the trials in at most $2\de(G)$ columns, such as $\wh E_{uv}$, and
with $b=n$ to the others.

\begin{lemma}\label{lem:dev}
In the setting of Lemma~\ref{lem:outcome}, let $b\in\{\de_0,\de(G),n\}$ and let $\Lambda$
be a set of trials with $Q(\Lambda)=\sum_{f\in\Lambda}Q_f\leq2b$. Let $Y$ be a
function of the trials in $\Lambda$ such that making any one of them inactive
changes $Y$ by at most $\beta=2M^3/b$, for every outcome of the other trials. Then
\begin{equation}\label{eq:dev}
 \Pr\Bigl[|Y-\E[Y]|>\frac{\sigma}{M}\Bigr]\leq\exp(-2b\gamma).
\end{equation}
\end{lemma}

\begin{proof}
We expose the trials of $\Lambda$ one at a time. Given the earlier trials,
let $\xi$ be the difference between the expectation of $Y$ given the outcome
of the current trial $f$ and the expectation if $f$ is inactive, where in both cases
we average over the later trials. As the second expectation does not depend on the outcome of
$f$, the martingale difference is $\xi-\E[\xi]$, with expectation over $f$ alone. We have $|\xi|\leq\beta$, and $\xi=0$ when $f$ is
inactive, so $\Pr[\xi\ne0]\leq2p_f$. For $|\lambda|\beta\leq1$
the inequality $e^x\leq1+x+x^2$ for $|x|\leq1$ gives
\[
 \E[e^{\lambda\xi}]\leq\exp(\lambda\E[\xi]+2p_f\lambda^2\beta^2),\qquad\text{hence}\qquad
 \E[e^{\lambda(\xi-\E[\xi])}]\leq\exp(2p_f\lambda^2\beta^2).
\]
Applying this
conditional bound successively, starting with the last trial, and using
$\sum_{f\in\Lambda}p_f\leq2\theta b$, we obtain
\[
     \E\bigl[e^{\lambda(Y-\E[Y])}\bigr]\leq\exp(4\lambda^2\theta b\beta^2).
\]
We take $\lambda=\pm4bM\gamma/\sigma$, so that $|\lambda|\sigma/M=4b\gamma$.
By~\eqref{eq:constants}, we have
\[
 |\lambda|\beta=\frac{8M^4\gamma}{\sigma}=o(1)\qquad\text{and}\qquad
 4\lambda^2\theta b\beta^2=\frac{256M^8\theta\gamma^2b}{\sigma^2}=o(b\gamma).
\]
Hence, by Markov's
inequality, the probability in~\eqref{eq:dev} is at most
\[
 2\exp(-(4-o(1))b\gamma)\leq\exp(-2b\gamma),
\]
as $b\gamma\geq\de_0\gamma\to\infty$.
\end{proof}

\subsection{Deviations}\label{sec:devs}
A quantity \emph{deviates} if it differs from its expectation by more than
$\sigma/M$, or from its conditional expectation if we first expose some trials.
By Lemma~\ref{lem:dev}, in each case below the probability of a deviation
is at most $\exp(-2b\gamma)$, given the exposed trials and hence also unconditionally.

To estimate the sizes and maximum degrees after deletion, we count the
proposals in a set $\mathcal J$ of lines, with multiplicity. We take
$\mathcal J=N_X(x)$, $N_U(u)$ and $U$, with $b=\de_0,\de(G),n$, respectively, and
consider the number of proposals in $\mathcal J$ divided by $b$. It depends only on the trials on the
lines of $\mathcal J$, over which $Q$ sums to $|\mathcal J|\leq b$. Making
one of them inactive changes it by at most $1/b$, and its expectation is
$\theta|\mathcal J|/b$, as $Q$ is doubly stochastic.

For each $S=L_i$ and $S=E_{ih}$, we apply Lemma~\ref{lem:dev} to the sum $\wh S$
computed with $\wh w$. The summation indices of $L_x$ and $E_{xy}$ are columns, and those of
$L_u$ and $E_{uv}$ are rows. A term of $\wh L_i$, $\wh E_{xy}$ or $\wh E_{uv}$ is at most
$M/n$, $M^2/(\de(G)n)$ or $M^2/(\de_0n)$, respectively. The graphs $G[U]$ and $H[X]$ have
at most $\de(G)n$ and $\de_0n$ ordered edges, and a column lies in at most $2\de(G)$ ordered
edges of $G[U]$ and a row in at most $2\de_0$ ordered edges of $H[X]$. So
\[
 \wh L_i\leq n\cdot\frac Mn,\qquad
 \wh E_{xy}\leq\de(G)n\cdot\frac{M^2}{\de(G)n},\qquad
 \wh E_{uv}\leq\de_0n\cdot\frac{M^2}{\de_0n},
\]
and thus $\wh S\leq M^2$. Changing the weights at one summation index, or deleting it,
changes $\wh L_i$, $\wh E_{xy}$ and $\wh E_{uv}$ by at most
\[
 \frac Mn,\qquad 2\de(G)\cdot\frac{M^2}{\de(G)n}=\frac{2M^2}n,\qquad 2\de_0\cdot\frac{M^2}{\de_0n}=\frac{2M^2}n,
\]
respectively, so it changes $\wh S$ by at most $2M^2/n$.

For $L_x$ and $E_{xy}$, we take $b=\de_0$ and let $\Lambda_S$ consist of the
trials on the rows in $N_X(x)$ and $N_X(x)\cup N_X(y)$, respectively. These
trials determine $\wh S$, and $Q(\Lambda_S)\leq2\de_0$. Making one of them inactive
changes the weights in at most $\de(G)$ columns, so it changes $\wh S$ by at most
\[
 \de(G)\cdot\frac{2M^2}{n}=\frac{2M^2\rho}{\de_0}\leq\frac{2M^3}{\de_0}.
\]
For $L_u$ and $E_{uv}$, we take $b=\de(G)$ and let $\Lambda_S$ consist of the trials
on the columns in $N_U(u)$ and $N_U(u)\cup N_U(v)$, respectively. The
corresponding bound is
\[
 \de_0\cdot\frac{2M^2}{n}=\frac{2M^2\rho}{\de(G)}\leq\frac{2M^3}{\de(G)}.
\]

For the sums after deletion, we first consider the deletions by proposals outside $\Lambda_S$, and we treat the
proposals in $\Lambda_S$ when we prove Lemma~\ref{lem:outcome}(c) in Section~\ref{sec:outcome-proof}.
We expose the trials of $\Lambda_S$, which determine $\wh S$. Let $S^*$ be
the sum obtained from $\wh S$ by omitting each term with a summation index on
which a trial outside $\Lambda_S$ proposes. These trials are independent of
$\wh S$, and $Q$ sums to at most $m\leq n$ over them. Making one of them
inactive changes the set of summation indices with a proposal outside
$\Lambda_S$ by at most one index, so it changes $S^*$ by at most $2M^2/n$, and
we take $b=n$.

To estimate the conditional expectation, note that $\Lambda_S$ lies in at most
$2\de_0$ rows if $S$ is $L_x$ or $E_{xy}$, and in at most $2\de(G)$ columns otherwise.
The line of a summation index is a column in the first case and a row in the
second, so it contains at most $2\de(G)$ trials of $\Lambda_S$, as $\de_0\leq\de(G)$.
Over them $Q$ sums to at most
\[
             2\de(G)\cdot \frac{2M}{m}\leq\frac{16M^3\de(G)}{n}=\frac{16M^3\rho}{\de_0}=o(\theta),
\]
as $m\geq n/(4M^2)$ by~\eqref{eq:cons} and~\eqref{eq:room}. Thus, as $Q$ sums
to one on each line, the trials outside $\Lambda_S$ on this line have $\sum p_f=\theta-o(\theta^2)$.
The probability $\prod(1-p_f)$ that none proposes lies between
$1-\sum p_f$ and $1-\sum p_f+(\sum p_f)^2/2$, so it is
$1-\theta+O(\theta^2)$. The $q$ lines indexing each term, one for a line sum and
two for an edge sum, are distinct parallel lines, so they avoid the proposals outside
$\Lambda_S$ independently, each with this probability. Since
$\wh S\leq M^2$, we obtain
\begin{equation}\label{eq:deletion}
 \E[S^*\mid\text{trials in }\Lambda_S]=(1-\theta)^q\wh S+O(M^2\theta^2).
\end{equation}

\subsection{The local lemma}\label{sec:lll}
We call the deviations of the number of proposals in $N_X(x)$ and of $\wh L_x$ and
$\wh E_{xy}$ \emph{deviations on rows}. When $n$ is large compared with $\de_0$,
there may be too many of them for a union bound. We use that each of them depends
only on the trials in at most $2\de_0$ rows.

Our bad events are the deviations and, for any two distinct conflicting
entries $f,g$, the event $A_{fg}$ that both are proposed, which has probability
$p_fp_g$.
Two distinct events are adjacent, written $A\sim A'$, if they depend on a common trial.
As the trials are independent, each bad event is mutually independent of the bad events not adjacent to it.
To apply the asymmetric local lemma~\cite[Section~5.1]{AS}, we need numbers $\mu_A\in[0,1)$ with $\Pr[A]\leq\mu_A\prod_{A'\sim A}(1-\mu_{A'})$ for every bad event $A$. We assign $\mu_A=e^{-b\gamma}$ to a deviation with parameter $b$, and $\mu_A=2p_fp_g$ and $b=1$ to $A=A_{fg}$. Table~\ref{tab:events} lists the bad events.

\begin{table}[ht]
\centering
\renewcommand{\arraystretch}{1.3}
\begin{tabular}{@{}lllll@{}}
\hline
Bad event & Deviating quantity & Depends on & $b$ & $\mu_A$\\
\hline
conflict $A_{fg}$ & --- & trials $f,g$ & $1$ & $2p_fp_g$\\
deviation on rows & proposals in $N_X(x)$; $\wh L_x$; $\wh E_{xy}$ & at most $2\de_0$ rows & $\de_0$ & $e^{-\de_0\gamma}$\\
other deviation & proposals in $N_U(u)$; $\wh L_u$; $\wh E_{uv}$ & at most $2\de(G)$ columns & $\de(G)$ & $e^{-\de(G)\gamma}$\\
other deviation & proposals in $U$; $S^*$ & all trials & $n$ & $e^{-n\gamma}$\\
\hline
\end{tabular}
\vspace{4pt}
\caption{The bad events of the local lemma. Numbers of proposals are divided by $b$, and
for $S^*$ the expectation is conditional on the trials in $\Lambda_S$.}\label{tab:events}
\end{table}

Next we bound the sum of $\mu_A$ over the bad events $A$ that depend on a trial in a
set $\Lambda$ of trials, and we write $A\sim\Lambda$ for such $A$. We use this bound for the trials of an event $A_{fg}$ or a deviation on rows and later for the trials determining a single product $D_x(u)D_x(v)D_y(u)D_y(v)$ of the sum~\eqref{eq:B} with $D=\wh w-1$.
If the trials of $\Lambda$ lie in at most $2\de_0$ rows, then
\begin{equation}\label{eq:lll}
 \sum_{A\sim\Lambda}\mu_A
 =O\bigl(Q(\Lambda)\theta^2M^2+\de_0^4e^{-\de_0\gamma}\bigr).
\end{equation}
For an arbitrary set $\Lambda$, the same bound holds with an extra term
$O(n\de_0e^{-\de_0\gamma})$.

We obtain the first term of~\eqref{eq:lll} by summing $2p_fp_g$ over
$f\in\Lambda$ and conflicting $g$. For a fixed $f=(z,u_0)$, $Q$ sums to one on the row and on the column of $f$, and the entries incompatible with $f$ lie in $N_X(z)\times N_U(u_0)$, which has at most $\de_0$ rows and $2m\de(G)/n$ columns by~\eqref{eq:cons}. As each entry of $Q$ is at most $2M/m$, $Q$ sums to at most
\[
    2+\de_0\cdot\frac{2m\de(G)}n\cdot\frac{2M}m=2+4M\rho\leq6M^2
\]
over the trials at entries conflicting with $f$.

There are $O(n\de_0)$ deviations on rows, each with $\mu_A=e^{-\de_0\gamma}$, which
gives the extra term. Trials in a row $z$ affect the numbers of proposals
in at most $\de_0$ sets $N_X(x)$, the sums for at most $\de_0$ rows
$x\in N_X(z)$ and the sums for at most $2\de_0^2$ edges incident with these rows. So
if the trials of $\Lambda$ lie in at most $2\de_0$ rows, then at most
\[
 2\de_0\bigl(\de_0+\de_0+2\de_0^2\bigr)=O(\de_0^3)
\]
deviations on rows depend on a trial in $\Lambda$. The other deviations are those of the numbers of proposals in $N_U(u)$ and $U$ and of the sums $\wh L_u$, $\wh E_{uv}$ and $S^*$.
There are $O(n^2)$ of them and each has $b\geq\de(G)$. Since $\rho \geq 1/2$, we have $n\leq2\de(H)\de(G)\leq2\de(G)^2$.
As $\nu^4e^{-\nu\gamma}$ decreases for $\nu\geq4/\gamma$, and hence for $\nu\geq\de_0$ as $\de_0\gamma\to\infty$, the contribution of these deviations is $O(\de(G)^4e^{-\de(G)\gamma})=O(\de_0^4e^{-\de_0\gamma})$ for every $\Lambda$.
This proves~\eqref{eq:lll} and the bound for an arbitrary $\Lambda$.

We now check the condition of the local lemma.
Every bad event $A$ with parameter $b$ depends on a set $\Lambda$ of trials
with $Q(\Lambda)\leq2b$. A deviation of $S^*$ depends also on the trials of
$\Lambda_S$ through its conditional expectation, so for $\Lambda$ we take all
trials, with $Q(\Lambda)=m\leq n$. For an event $A_{fg}$ or a deviation on
rows, the trials of $\Lambda$ lie in at most $2\de_0$ rows. Any other deviation has
$b\geq\de(G)$, so the extra term is $O(b\de_0^2e^{-\de_0\gamma})$, as
\[
 n\de_0\leq2\de_0^2\de(G)\leq2b\de_0^2.
\]
In either case we obtain
\[
 \sum_{A'\sim A}\mu_{A'}=O(b\theta^2M^2+b\de_0^2e^{-\de_0\gamma}+\de_0^4e^{-\de_0\gamma})=o(b\gamma),
\]
as $\theta^2M^2=M^{-78}$ and $\de_0\gamma=\Theta(M^{30})$.
Each $\mu_A$ is at most $1/2$, as $e^{-b\gamma}\leq e^{-\de_0\gamma}\to0$ for a deviation and $2p_fp_g\leq2\theta^2<1/2$ for an event $A_{fg}$.
Since $1-x\geq e^{-2x}$ for $0\leq x\leq1/2$,
\[
 \prod_{A'\sim A}(1-\mu_{A'})\geq\exp(-o(b\gamma)),
\]
which is at least $1/2$ for an event $A_{fg}$ and at least $e^{-b\gamma}$
for a deviation. Thus
\[
 \Pr[A]\leq\mu_A\prod_{A'\sim A}(1-\mu_{A'})
\]
by~\eqref{eq:dev} and the probabilities $p_fp_g$. 
By the asymmetric Lov\'asz local lemma, the event $\mathcal G$ that no bad event occurs has positive probability.

\subsection{Bounding \texorpdfstring{$\mathcal B$}{B}}\label{sec:boundB}
We first estimate $\E[\mathcal B(\wh w-1)]$ and then show that conditioning
on $\mathcal G$ changes it by $o(\gamma)$. If the four factors of a product $D_x(u)D_x(v)D_y(u)D_y(v)$ of the sum~\eqref{eq:B} for $\mathcal B(\wh w-1)$ depended on disjoint trials, its expectation would be the corresponding product of entries of $w-1$, so we replace shared trials by independent copies.

To define the copies, we fix a product
\[
 P=D_x(u)D_x(v)D_y(u)D_y(v)
\]
in $\mathcal B(\wh w-1)$, where
$D=\wh w-1$, so each factor has absolute value at most $M$ and $|P|\leq M^4$.
We count its four entries with multiplicity, so that there are four even if
$x=y$ or $u=v$.
Recall that each entry $\wh w_e$ depends only on the trials $f\perp e$. For
each trial whose rectangle contains two or more of these entries, we use its
outcome at the first such entry in the order $(x,u),(x,v),(y,u),(y,v)$
and independent copies of it at the others. The four
factors of the resulting product $\tilde P$ then depend on disjoint sets of
independent trials, and each has its original distribution. Since $\E[\wh w]=w$ entrywise,
$\E[\tilde P]$ is the corresponding product of entries of $w-1$.

The products $P$ and $\tilde P$ agree unless one of the trials we copied or one of
its copies is active. For a given such $f$ this has
probability at most $8p_f$, as we use at most four independent outcomes.
To count the products with two or more entries in the rectangle of $f$,
note that the rectangle must contain two entries in a common row or column.
Indeed, if it contains $(x,u)$ and $(y,v)$, or $(x,v)$ and $(y,u)$, it contains all four. For a common row,
we have two choices for whether that row is $x$ or $y$, at most $\de_0$ choices of that row,
$\de(G)^2$ choices of the two columns in the rectangle and $n$ choices of the other row.
Including the common column case gives at most
\[
 2n(\de_0\de(G)^2+\de_0^2\de(G))\leq4n\de_0\de(G)^2
\]
products. Since $|P-\tilde P|\leq2M^4$ and
$\sum_fp_f=\theta m\leq\theta n$, we obtain
\[
 \E[\mathcal B(\wh w-1)]\leq\mathcal B(w-1)+\frac{2M^4\cdot8\theta n\cdot4n\de_0\de(G)^2}{n^4}
 =\mathcal B(w-1)+\frac{64\theta M^4\rho^2}{\de_0}=\mathcal B(w-1)+o(\gamma),
\]
since $\rho\leq\log\de_0\leq M$ and $\de_0=(M/2)^{100}$.

We now condition on $\mathcal G$. For a given $P$, let $\Lambda$ be the
set of trials $f$ incompatible with at least one of the four entries of $P$.
They lie in at most $2\de_0$ rows, and
\[
 Q(\Lambda)\leq4\cdot4M\rho\leq16M^2
\]
as for the first term of~\eqref{eq:lll}. So~\eqref{eq:lll} gives
\[
 \sum_{A\sim\Lambda}\mu_A=O(\theta^2M^4+\de_0^4e^{-\de_0\gamma})=O(M^{-76}).
\]
Let $\mathcal G_0$ be the event that no bad event $A\not\sim\Lambda$ occurs.
It depends only on the trials outside $\Lambda$, so it is independent of $P$.
The standard inductive proof of the Lov\'asz local lemma (see~\cite[Section~5.1]{AS}) shows that
$\Pr[A\mid\bigcap_{A'\in\mathcal S}\overline{A'}]\leq\mu_A$ for every bad event $A$
and every set $\mathcal S$ of bad events not containing $A$. Hence
\[
 \Pr[\overline{\mathcal G}\mid\mathcal G_0]\leq\sum_{A\sim\Lambda}\mu_A=O(M^{-76}).
\]
Since $\mathcal G\subseteq\mathcal G_0$ and $\Pr[\mathcal G]>0$, we have
\[
    \E[P]=\E[P\mid\mathcal G_0] =\Pr[\mathcal G\mid\mathcal G_0]\,\E[P\mid\mathcal G] +\E\bigl[P\,\ind[\overline{\mathcal G}]\bigm|\mathcal G_0\bigr].
\]
Subtracting this from $\E[P\mid\mathcal G]$ and using $1-\Pr[\mathcal G\mid\mathcal G_0]=\Pr[\overline{\mathcal G}\mid\mathcal G_0]$ and $|P|\leq M^4$, we obtain
\[
    \bigl|\E[P\mid\mathcal G]-\E[P]\bigr| \leq2M^4\Pr[\overline{\mathcal G}\mid\mathcal G_0]=O(M^{-72})=o(\gamma).
\]
There are at most $n^4$ products, so
\[
     \E[\mathcal B(\wh w-1)\mid\mathcal G]\leq\mathcal B(w-1)+o(\gamma).
\]

\subsection{Completing the proof of Lemma~\ref{lem:outcome}}\label{sec:outcome-proof}
By the bound on $\E[\mathcal B(\wh w-1)\mid\mathcal G]$, we can fix an outcome in $\mathcal G$
with $\mathcal B(\wh w-1)\leq\mathcal B(w-1)+\gamma$. In particular, no two proposals conflict,
and we check~(a), (b) and~(c) in turn.

For~(a), since no two proposals conflict, each set $\mathcal J$ loses exactly one line
for each proposal counted in it. As the number of proposals in $\mathcal J$
divided by $b$ does not deviate,
the set $\mathcal J'$ of the remaining lines of $\mathcal J$ satisfies
\[
 \bigl||\mathcal J'|-(1-\theta)|\mathcal J|\bigr|\leq \frac{b\sigma}{M}.
\]
Taking $\mathcal J=U$, $N_X(x)$ and $N_U(u)$, we obtain~\eqref{eq:size} for the
next round, since $t_{j+1}=(1-\theta)t$ and
$(1-\theta)j\sigma+\sigma/M\leq(j+1)\sigma$.

For~(b), deleting rows only removes squares from the expression~\eqref{eq:B} of $\mathcal B$ as a sum over pairs of rows, and deleting columns only removes squares from the expression~\eqref{eq:Bcol} over pairs of columns. Thus
\[
 \mathcal B(w'-1)\leq\mathcal B(\wh w-1)\leq\mathcal B(w-1)+\gamma.
\]

Finally, for~(c), let $S$ be a line or edge sum whose lines remain, as in Lemma~\ref{lem:outcome}, and let $b$
be the parameter used for $\wh S$. As $S^*$ already omits the terms deleted
by proposals outside $\Lambda_S$, the difference between $S'$ and $S^*$ comes
only from the proposals in $\Lambda_S$. The trials of $\Lambda_S$ lie in at most $2b$
rows if $S$ is $L_x$ or $E_{xy}$, and in at most $2b$ columns otherwise. As no two proposals conflict,
each of these lines contains at most one proposal, and each proposal deletes
at most one summation index. So
\[
 |S'-S^*|\leq2b\cdot\frac{2M^2}{n}\leq\frac{4M^2\rho}{\de_0}.
\]
As neither $\wh S$ nor $S^*$ deviates, by~\eqref{eq:deletion}, we obtain
\[
 |S'-(1-\theta)^q\E[\wh S]|\leq\frac{2\sigma}{M}+O(M^2\theta^2)+\frac{4M^2\rho}{\de_0}=o(\sigma)
\]
by~\eqref{eq:constants} and $\rho\leq\log\de_0\leq M$, as noted at the beginning of Section~\ref{sec:conc}. This proves~\eqref{eq:claim}
and completes the proof of Lemma~\ref{lem:outcome}.

\section{Completing the packing by rotations}\label{sec:finish}

After $T$ rounds the remaining degrees are small enough that under any
bijection most of the discounted weight on each line is still available.
We use~\eqref{eq:spread} and its transpose to find four vertices whose images we rotate.
This adapts the vertex-swap argument of~\cite{SS}, \cite{KKY08} and~\cite{KL}
to the weighted setting, where an entry may have discounted weight zero and the weights are only bounded by $M$, which prevents a direct two-vertex swap.

\begin{proof}[Proof of Lemma~\ref{lem:finish}]
Take a $T$-good state, let $t=t_T$ and write $\phi=\Phi(w)$. By~\eqref{eq:constants}, \eqref{eq:cons}, \eqref{eq:room} and
$n=\de(H)\de(G)/\rho\geq\de_0^2/\log\de_0\geq\de_0^2/M$,
\[
 m\geq \frac{tn}{2}\geq\frac{\de_0^2}{4M^3}\qquad\text{and}\qquad \frac{m}{n}\leq2t\leq2M^{-2}.
\]

For a bijection $\pi:X\to U$, call $x\in X$ \emph{bad} if $\phi_x(\pi(x))=0$ or
$\pi(x)\pi(y)\in E(G)$ for some $y\in N_X(x)$. If no vertex is bad, then $\pi$ extends
the partial packing to a packing, as every entry with positive discounted weight
is compatible with the partial packing. We choose $\pi$ minimizing the number of bad
vertices and suppose $x$ is bad.

Consider the digraph on $X$ with an arc $y\to z$ of weight $\phi_y(\pi(z))$ if
\[
    \phi_y(\pi(z))>0,\qquad z\notin N_H[y],\qquad N_G(\pi(z))\cap\pi(N_X(y))=\varnothing.
\]
Thus, if the neighbors of $y$ keep their images and $y$ takes the image of $z$, then $y$ is not bad and no neighbor of $y$ becomes bad. We seek a directed four-cycle through $x$ in this digraph whose vertices are independent in $H$.

For every vertex, the arcs leaving it and the arcs entering it each have
total weight at least $(7/8-o(1))m$.
Indeed, the row of a vertex $y$ and the column of $\pi(z)$ for a vertex $z$
have weight at least $7m/8$ in $\phi$ by~\eqref{eq:cons}.
At most $\de_0+1$ entries on either line fail the condition $z\notin N_H[y]$.
The condition $N_G(\pi(z))\cap\pi(N_X(y))=\varnothing$ fails only if there
are edges $yy'\in E(H[X])$ and $\pi(y')\pi(z)\in E(G[U])$, so it fails for at
most $\de(H[X])\de(G[U])$ entries on either line. Since $\phi\leq M$,
by~\eqref{eq:cons} the total weight lost on the line is at most
\[
 M(\de_0+1)+M\de(H[X])\de(G[U])\leq M(\de_0+1)+M\cdot\frac{2m\de_0}n\cdot\frac{2m\de(G)}n
 =M(\de_0+1)+\frac{4M\rho m^2}n .
\]
This is $o(m)$ by the bounds on $m$, as
$\rho\leq\log\de_0$ and $M=2\de_0^{1/100}$.

To choose the vertex opposite $x$ on the cycle,
let $Z^+$ and $Z^-$ be the sets of vertices reached from $x$ by more than
$\de_0+1$ walks of length two in the digraph and in its reverse, respectively.
Both sets have at least $(7/8-o(1))m$ vertices.
Indeed, let $Y$ be the set of outneighbors of $x$ in the digraph or in its reverse,
and let $Z$ be $Z^+$ or $Z^-$, respectively. Then $Z$ is the set of vertices receiving more
than $\de_0+1$ arcs from $Y$. Also $|Y|\geq m/(2M)$, as arcs have weight at most $M$.
In the digraph, we apply~\eqref{eq:spread} with $\phi$ in place of $w$ to
$Y\times\pi(Z)$, so the arcs from $Y$ to $Z$ have total weight at most
$|Y|(|Z|+m/(8M))$. In the reverse digraph, the arcs from $Y$ to $Z$ are the arcs from
$Z$ to $Y$ of the digraph, and we obtain the same bound by applying the transpose
of~\eqref{eq:spread} to $Z\times\pi(Y)$. Each of the at most $m$ other vertices receives arcs of total weight at most
$M(\de_0+1)$ from $Y$. Hence
\[
 \Bigl(\frac78-o(1)\Bigr)m|Y|\leq|Y|\Bigl(|Z|+\frac m{8M}\Bigr)+M(\de_0+1)m .
\]
As
\[
 \frac{M(\de_0+1)}{|Y|}\leq\frac{2M^2(\de_0+1)}{m}=o(1),
\]
we obtain $|Z|\geq(7/8-o(1))m$.

Thus
\[
 |Z^+\cap Z^-|\geq(3/4-o(1))m>\de_0+1.
\]
We choose $z\in Z^+\cap Z^-$ outside $N_H[x]$, then $y$ with $x\to y\to z$. As $z\in Z^-$, there
are more than $\de_0+1$ choices of $x'$ with $z\to x'\to x$, so we can choose one
outside $N_H[y]$, which has at most $\de_0+1$ vertices (Figure~\ref{fig:rotation}).

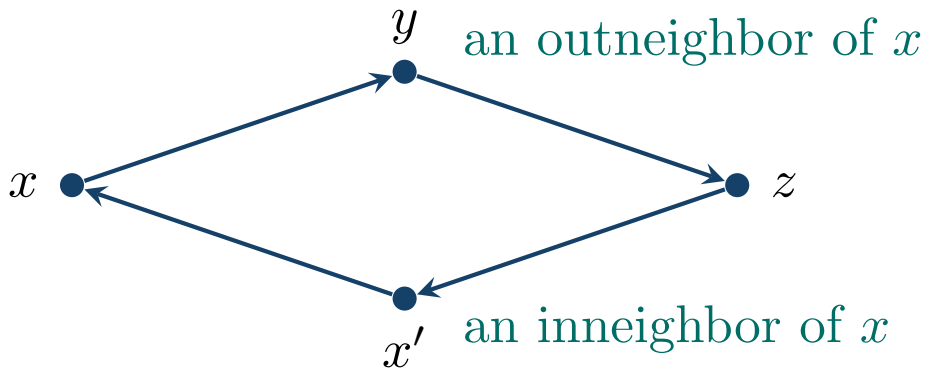
\begin{figure}[ht]
\centering
\begin{tikzpicture}[font=\small,>=stealth,
  v/.style={circle,fill=ink,inner sep=1.6pt}]
\node[pine,anchor=west] at (2.45,0.95) {an outneighbor of $x$};
\node[pine,anchor=west] at (2.45,-0.95) {an inneighbor of $x$};
\node[v,label=left:$x$] (x) at (0,0) {};
\node[v,label={[label distance=-1pt]above:$y$}] (y) at (2.2,0.75) {};
\node[v,label=right:$z$] (z) at (4.4,0) {};
\node[v,label={[label distance=-1pt]below:$x'$}] (xp) at (2.2,-0.75) {};
\draw[->,thick,ink] (x)--(y);
\draw[->,thick,ink] (y)--(z);
\draw[->,thick,ink] (z)--(xp);
\draw[->,thick,ink] (xp)--(x);
\end{tikzpicture}
\caption{The rotation in the proof of Lemma~\ref{lem:finish}. The tail of an arc may
take the image of its head. The vertex $z$ receives more than $\de_0+1$ arcs from the
outneighbors of $x$ and sends more than $\de_0+1$ arcs to the inneighbors of $x$.}
\label{fig:rotation}
\end{figure}

The four vertices are distinct and independent in $H$, by the arc
conditions for consecutive pairs and our choices of $z\notin N_H[x]$ and
$x'\notin N_H[y]$. We give each of them the image of its successor on the cycle
$x\to y\to z\to x'\to x$.
All their neighbors keep their images, so by the arc conditions none
of the four is now bad and no other vertex becomes bad. This contradicts
the choice of $\pi$.
\end{proof}

\section{Graphs that do not pack}\label{sec:sharp}

We prove Theorem~\ref{thm:main}\ref{part:nopack} in the following stronger form,
which we also need for the threshold~\eqref{eq:threshold}.

\begin{theorem}\label{thm:sharp}
There is an absolute constant $C\geq1$ such that the following holds for all positive
integers $n$ and all real $r\geq2$. For any desired values of $\de(H)$ and $\de(G)$
with $1\leq\de(H),\de(G)<n$ and
\[
 \de(H)\de(G)\geq CnL(n/\max\{\de(H),\de(G)\}),
\]
there are graphs $H$ and $G$ on $n$
vertices with these maximum degrees and chromatic numbers at most $r$ that do not pack.
\end{theorem}

Theorem~\ref{thm:sharp} implies Theorem~\ref{thm:main}\ref{part:nopack}. Indeed,
if $\de(H)\de(G)\geq CnL(\de_0)$, then $\de(H)\de(G)\geq n$, so
\[
 \frac{n}{\max\{\de(H),\de(G)\}}\leq\de_0\qquad\text{and}\qquad
 L(n/\max\{\de(H),\de(G)\})\leq L(\de_0).
\]

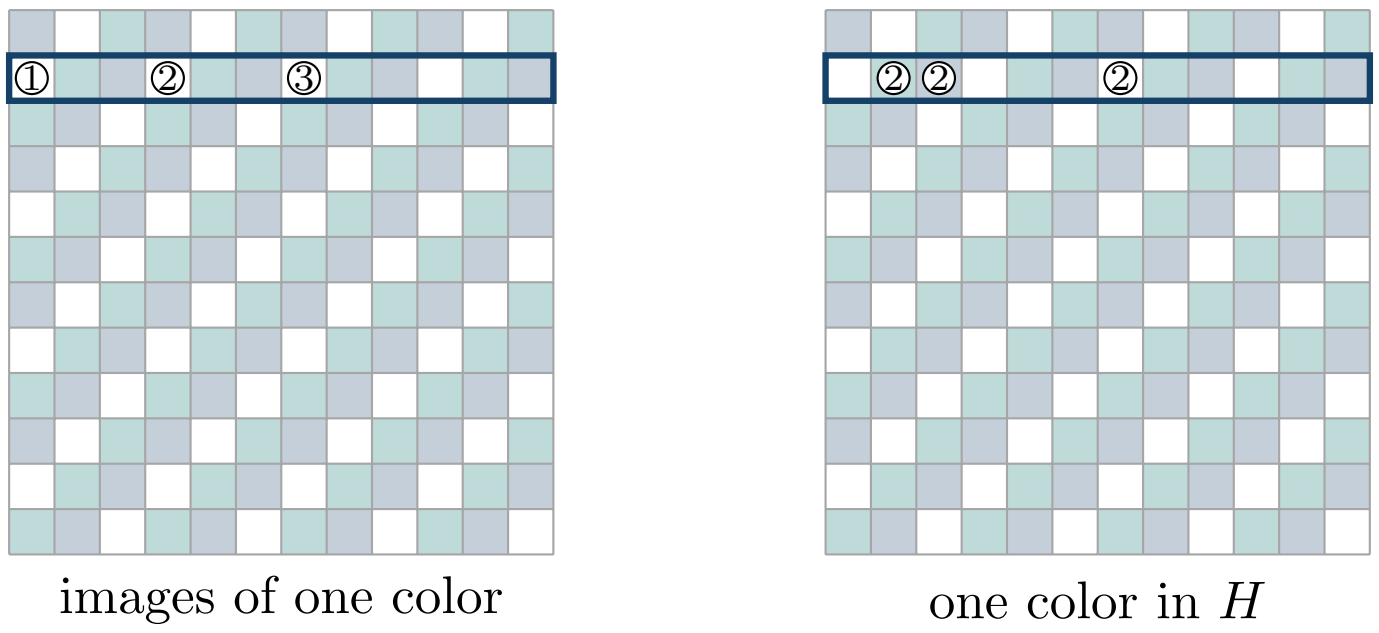
\begin{figure}[ht]
\centering
\begin{tikzpicture}[x=.3cm,y=.3cm,font=\scriptsize,
  dot/.style={circle,draw=black,fill=white,inner sep=0pt,minimum size=2.1mm,font=\tiny}]
\foreach \panel/\shift in {0/0,1/5.4}{
\begin{scope}[xshift=\shift cm]
\foreach \i in {1,...,12}{\foreach \j in {1,...,12}{
  \pgfmathtruncatemacro{\c}{mod(\i+\j,3)}
  \ifnum\c=1 \fill[pine!25] (\j-1,12-\i) rectangle (\j,13-\i);\fi
  \ifnum\c=2 \fill[ink!25] (\j-1,12-\i) rectangle (\j,13-\i);\fi
}}
\draw[black!35,step={(1,1)}] (0,0) grid (12,12);
\draw[ink,very thick] (0,10) rectangle (12,11);
\ifnum\panel=0
  \foreach \j/\a in {1/1,4/2,7/3}{\node[dot] at (\j-.5,10.5) {$\a$};}
  \node[font=\small] at (6,-1) {images of one color};
\fi
\ifnum\panel=1
  \foreach \j in {2,3,7}{\node[dot] at (\j-.5,10.5) {$2$};}
  \node[font=\small] at (6,-1) {one color in $H$};
\fi
\end{scope}}
\end{tikzpicture}
\caption{The grid for $q=12$, with its cells colored by $b=3$ colors, shown as
shades. The dots are the images of three vertices of one bin, labeled by their colors in $H$.
Vertices of different colors are adjacent in $H$ if they lie in the same bin, and
in $G$ if they share a row or a column. So in a packing, the vertices of a bin
whose images lie on a line, here the outlined row, have images of one color, as on
the left, or have one color in $H$, as on the right.}\label{fig:grid}
\end{figure}

We use the construction outlined in Section~\ref{sec:outline}.
We partition $V(G)$ among the $q^2$ cells of a $q\times q$ grid, with $q$ of
order $n/\max\{\de(H),\de(G)\}$, and color the cells so that each color
appears equally often on every row and every column. For $H$, we color $V(H)$
nearly evenly and cut an initial part of each of $\Theta(\rho)$ independent
random orderings of $V(H)$ into disjoint groups of $100q$ vertices, called
\emph{bins}. In each bin and on each row and each column of the grid, we join
vertices of different colors. In this section a \emph{line} is a row or a
column of the grid.
Consider the vertices of a bin whose images lie on a given
line. In a packing, they all have the same color in $H$ or their images all
have the same color in $G$ (Figure~\ref{fig:grid}). Because these edges of $G$
depend only on the cells, we sum over at most $q^{2n}$ assignments of cells
respecting the cell sizes rather than over all bijections.
Since each bin has size $100q$, much larger than the number $2q$ of lines of the grid, the probability that a bin satisfies one such color condition on every line is much smaller than the reciprocal of the number of ways to choose these $2q$ conditions. Multiplying the product of this probability and this number of ways over the bins of the $\Theta(\rho)$ independent orderings gives a bound much smaller than $q^{-2n}$, which compensates for the $q^{2n}$ assignments.

\begin{proof}[Proof of Theorem~\ref{thm:sharp}]
Inside this proof, we write $\de_1$ and $\de_2$ for the desired values of $\de(H)$
and $\de(G)$. By symmetry, we may assume $\de_1\leq\de_2$. Suppose that
$\de_1\de_2\geq Cn\kappa$, where $\kappa=L(n/\de_2)$ and $C$ is a sufficiently large absolute constant.
As $\kappa\geq1$ and $\de_2<n$, this implies $\de_2\geq\de_1>C$.
If $\de_2\geq n/2$, let $G=K_{\de_2,n-\de_2}$, and let $H$ be a spanning tree
of maximum degree $\de_1$ obtained by extending one leaf of a star with $\de_1$ edges
to a path. Both graphs are bipartite, and they do not pack, as $H$ is a connected
spanning graph while $\overline G$ is disconnected.

Now let $\de_2<n/2$. We use $b=\lfloor\min\{r,n/\de_2\}\rfloor\geq2$ colors.
Let the side length $q$ of the grid be the least multiple of $b$ with
$q\geq4n/\de_2$, so that each color can have $q/b$ cells on each line. We set
\[
 n'=q^2\lceil n/q^2\rceil,\quad N=\lfloor n/(10^4q)\rfloor,\quad
 \ell=\lfloor\de_1/(100q)\rfloor ,
\]
and we construct $H$ and $G$ as follows.
\begin{enumerate}[(C1),leftmargin=*,topsep=1.2ex,itemsep=.6ex,parsep=0pt]
\item Place the $n$ vertices of $G$ in the cells of a $q\times q$ grid, at
most $n'/q^2$ per cell. Give the cell $(i,j)$ and its vertices the color
$B(i,j)=1+((i+j)\bmod b)$, and join vertices of different colors sharing a row
or a column.
\item Color $V(H)$ by $A$ with colors $1,\dots,b$ and classes
of size at most $\lceil n/b\rceil$. Split the first $100qN$ vertices of each of
$\ell$ independent uniformly random orderings of $V(H)$ into $N$ bins of $100q$
consecutive vertices, and join vertices of different $A$-colors in the same bin.
\item In each graph, join a vertex of a smallest nonempty color class to
nonneighbors outside its class until its degree is $\de_1$ in $H$ and $\de_2$ in $G$.
\end{enumerate}

We first check the degrees and the colorings. As $b\leq n/\de_2$, we have
\[
 q<\frac{4n}{\de_2}+b\leq\frac{5n}{\de_2}.
\]
As $\de_2^2\geq\de_1\de_2\geq Cn$, this gives $q^2/n<25/C$, so
\[
 \frac{n'}{n}<1+\frac{q^2}{n}=1+O(1/C).
\]

As $b$ divides $q$, every line has at most $n'/q$ vertices and at most
$n'/(qb)$ of each color. Before step~(C3), $\de(G)<2n'/q<\de_2$ since $q\geq4n/\de_2$ and $n'<2n$.
Also
\[
 \de(H)\leq\ell(100q-1)<\de_1.
\]
In $G$, each color occupies $q^2/b$ cells, so each color class has at most
$n'/b$ vertices. In $H$, each color class has at most $\lceil n/b\rceil\leq n'/b$
vertices, as $b$ divides $n'$. As $n'/b<n$, at least two classes are nonempty in each graph. Hence
the class chosen in step~(C3), a smallest nonempty one, has at most $n/2$ vertices, and
at least $n/2>\de_2$ vertices lie outside it. Therefore, in step~(C3) the chosen vertex of each graph reaches the desired
degree, and the colorings remain proper. Step~(C3) increases the degree of every vertex other than the
chosen one by at most one, so the strict bounds above imply $\de(H)=\de_1$ and $\de(G)=\de_2$.
Both graphs are $b$-colorable, with $b\leq r$.

It remains to show that with positive probability $H$ and $G$ do not pack. Adding
edges cannot create a packing, so we use only the edges from steps~(C1) and~(C2).
An assignment of cells to the vertices of $H$ gives each $x\in V(H)$ a row, a
column and the color $B(x)$ of its cell. A packing gives such an assignment, in which each vertex of $H$
gets the cell of its image. We consider only assignments that use
each cell as many times as it has vertices in $G$. There are at most
$q^{2n}$ such assignments.

In a packing, for each bin and each line, $A$ or $B$ is constant on the vertices of the bin whose images lie on the line. Indeed, if $A(x)\ne A(y)$ for two of them, then $xy\in E(H)$ by step~(C2), so $B(x)=B(y)$ by step~(C1). Each of the other vertices differs in $A$ from $x$ or $y$ and hence also has color $B(x)$.

A choice of constraints assigns to each bin and each line a
constraint $A=c$ or $B=c$ with $1\leq c\leq b$. Given such a choice, a vertex is \emph{eligible} for
a bin if it satisfies the constraints of this bin for its row and its column.
Thus a packing gives an assignment of cells and a choice of constraints
making every vertex in a bin eligible for that bin.

For any assignment of cells and any choice of constraints, at most $b^{-1/4}n'$ vertices are eligible for each bin.
To see this, fix a bin. The constraints and eligibility below refer to this bin.
A constraint $B=c$ leaves only the $q/b$ cells of color $c$ on its line, which hold at most $n'/(qb)$ vertices. A constraint $A=c$ leaves all cells, but an eligible vertex whose
row and column both have the constraint $A=c$ lies in the $A$-class $c$ and in a cell
where two such lines meet. We therefore count the eligible vertices on each line with a constraint on $B$
separately, and for each $c$ on all lines with the constraint $A=c$ together.

We give each eligible vertex a \emph{charge} of $1/2$ on each of its two lines and an extra
charge of $\sqrt b$ on each of its lines with a constraint on $B$. If it has no such
line, its row and column both have the constraint $A=c$, where $c$ is its
$A$-color, and we give it an extra charge of $\sqrt b$ on the group of all lines with this
constraint.
A line with constraint $B=c$ contains at most $n'/(qb)$ eligible vertices, those
of color $c$, so it receives charge at most $(1/2+\sqrt b)n'/(qb)\leq n'/q$, as $b\geq2$.
If $s_c$ rows and $t_c$ columns have the constraint $A=c$, the vertices with extra
charge on their group lie in the $A$-class $c$, which has at most $n'/b$ vertices, and in
$s_ct_c$ cells, each with at most $n'/q^2$ vertices. As each
line has at most $n'/q$ vertices, the group receives charge at most
\[
 \frac{(s_c+t_c)n'}{2q}+\sqrt b\,n'\min\Bigl\{\frac1b,\frac{s_ct_c}{q^2}\Bigr\}
 \leq\Bigl(\frac{s_c+t_c}2+\sqrt{s_ct_c}\Bigr)\frac{n'}q\leq(s_c+t_c)\frac{n'}q ,
\]
where we bound the minimum by the geometric mean and then use the AM--GM inequality.
As each line has one constraint, the $2q$ lines receive total charge at most $2q\cdot n'/q=2n'$, while each eligible
vertex has charge at least $1+\sqrt b\geq2b^{1/4}$. So at most $b^{-1/4}n'$ vertices
are eligible.

For a fixed assignment of cells and a fixed choice of constraints, we first bound the
probability that every vertex in a bin is eligible for that bin.
In each ordering, we expose the first $100qN$ vertices one at a time. As $\de_2>C$, we have $100q<500n/\de_2\leq n/200$, so
\begin{equation}\label{eq:bins}
 \frac{n}{200}\leq \frac{n}{100}-100q\leq100qN\leq \frac{n}{100}.
\end{equation}
Given the earlier ones, the next vertex is
uniform among at least $n-100qN\geq0.99n$ vertices, and its position determines
its bin. So it is eligible for its bin with conditional probability at most
\[
 (100/99)(n'/n)b^{-1/4}\leq b^{-1/5},\qquad\text{as}\qquad
 (100/99)(1+O(1/C))\leq2^{1/20}\leq b^{1/20}.
\]
As the orderings are independent, all $100qN\ell$ exposed vertices are eligible
with probability at most $b^{-20qN\ell}$. There are $(2b)^{2qN\ell}$ choices of constraints.
As $r^{\kappa}\geq n/\de_2$ and $(n/\de_2)^{\kappa}\geq n/\de_2$, we have
\[
 \frac{n}{\de_2}\leq\min\{r,n/\de_2\}^{\kappa}<(b+1)^{\kappa}\leq b^{2\kappa}.
\]
Since $q<5n/\de_2$, we obtain $\log_bq=O(\kappa)$.
Summing over all assignments of cells and all choices of constraints, and using
$2b\leq b^2$, we obtain
\[
 \Pr[H\text{ and }G\text{ pack}]
 \leq q^{2n}(2b)^{2qN\ell}b^{-20qN\ell}
 \leq b^{O(n\kappa)+4qN\ell-20qN\ell}.
\]
This is less than $1$, as $qN\ell\geq n\ell/(2\cdot10^4)$ by~\eqref{eq:bins} and, by $q<5n/\de_2$,
\[
 \ell=\lfloor\de_1/(100q)\rfloor=\Omega(\de_1\de_2/n)=\Omega(C\kappa).
\]
\end{proof}

\section{A polynomial degree bound for asymptotic packing}\label{sec:bec}

We prove Theorem~\ref{thm:bec} without the independent sets $I_f$ and without discounting.
We set the weights of the entries incompatible with a proposal to zero and divide each surviving weight by its survival probability. If this probability is at least $1-p$, a weight bound $W$ becomes $W/(1-p)$, lowering $1/W$ by $p/W$. Because $p$ is at most roughly $\rho W\theta t$ when a proportion $t$ of the vertices remains, the factor $W$ cancels and $1/W$ stays above $1/M$ across all rounds when $\rho\leq1-2/M$.

\begin{proof}[Proof of Theorem~\ref{thm:bec}]
By symmetry and the Sauer--Spencer theorem~\cite{SS}, we may assume that
$\de(H)\leq\de(G)$, so that $\de_0=\de(H)$, and $\rho\geq1/2$. We use the constants of~\eqref{eq:constants} other than
$k$ and $K$. As $M=2\de_0^{1/100}$, the condition on $\de(H)\de(G)$ in
Theorem~\ref{thm:bec} is equivalent to $\rho\leq1-2/M$. In particular,
$\rho<1\leq\log\de_0$. We take $\Phi(w)=w$. Then $nL_i$ is the sum of the weights
on line $i$, and the new weights below keep its expectation.

After $j$ rounds, with $t=t_j$, we require the size and
degree bounds~\eqref{eq:size}, the bound~\eqref{eq:rect} on $\mathcal B(w-1)$,
compatibility of every entry of positive weight with the partial packing, and
\[
 L_i\geq t-j\sigma,\qquad 0\leq w_x(u)\leq\frac1{g(t)},\qquad
 g(t)=t+\frac{1-t}M .
\]
These hold initially with all weights one. Here $g(t)$ plays the role of $1/W$ above.
As $t$ decreases from $1$ to $0$, $g(t)$ decreases from $1$ to $1/M$, so all weights
are at most $M$, and the consequences~\eqref{eq:cons} and~\eqref{eq:spread}, with its transpose, follow as in Section~\ref{sec:round}
from~\eqref{eq:room}, \eqref{eq:size}, \eqref{eq:rect} and $L_i\geq t-j\sigma$.

Next we show that the requirements after $j<T$ rounds carry over to $j+1$ rounds.
By~\eqref{eq:room} and~\eqref{eq:size}, $j\sigma/t=o(M^{-4})$
and $m=(1+o(M^{-4}))tn$. Each line has weight at least
$(t-j\sigma)n\geq(1-1/(8M))m$. By this bound,~\eqref{eq:spread} and its transpose, we can apply Lemma~\ref{lem:balance} with
$\eta=1/(8M)$ and obtain a doubly stochastic $Q$ with
\[
 Q_x(u)\leq \frac{w_x(u)}{(1-1/(2M))m}\leq\frac{2M}{m}.
\]

We make trials for $Q$ in which the trial $f$ proposes $f$ with probability
$p_f=\theta Q_f$ and is inactive otherwise. For each entry $e$, we set
\[
 \wh w_e=w_e\prod_{f\perp e}\frac{\ind[f\text{ does not propose}]}{1-p_f} .
\]
By independence $\E[\wh w_e]=w_e$, and $\wh w_e=0$ if a proposal is incompatible
with $e$.

We show that $\wh w_e\leq1/g(t_{j+1})$. As $\wh w_e\leq w_e/\prod_{f\perp e}(1-p_f)$
and $w_e\leq1/g(t)$, it suffices to show that
\[
 g(t)\prod_{f\perp e}(1-p_f)\geq g(t_{j+1}).
\]
There are at most $(t+j\sigma)^2\rho n$ entries incompatible
with $e$, by~\eqref{eq:size}. From this bound, the bound on $Q$ and $g(t)w_f\leq1$,
we obtain
\[
\begin{gathered}
 g(t)\Bigl(1-\prod_{f\perp e}(1-p_f)\Bigr)\leq g(t)\sum_{f\perp e}p_f
 \leq\theta\,\frac{(t+j\sigma)^2n}{m}\,\frac{\rho}{1-1/(2M)}
 \leq(1-1/M)\theta t=g(t)-g(t_{j+1}),\\
 \text{since }\frac{(t+j\sigma)^2n}{m}=(1+o(M^{-4}))t\text{ and }\frac{\rho}{1-1/(2M)}\leq1-\frac{3}{2M}.
\end{gathered}
\]
So $\wh w_e\leq1/g(t_{j+1})\leq M$.

Each new weight $\wh w_e$ lies in $[0,M]$, depends only on the trials
$f\perp e$ and has expectation $w_e$. Thus Lemma~\ref{lem:outcome} yields an outcome of the
round with~\eqref{eq:size} and~\eqref{eq:rect} for the next round.
By~\eqref{eq:claim}, for each remaining line, we have
\[
 L_i'=(1-\theta)\E[\wh L_i]+o(\sigma)=(1-\theta)L_i+o(\sigma) \geq t_{j+1}-(j+1)\sigma.
\]
The proposed entries have positive weight at the start of the round, and no two of them conflict. Hence they extend the
partial packing, and $\wh w_e>0$ implies $w_e>0$ and compatibility with every
proposal.

After $T$ rounds, we complete the packing as in the proof of Lemma~\ref{lem:finish}.
Besides~\eqref{eq:cons},~\eqref{eq:room},~\eqref{eq:spread} and its transpose, that proof uses only $t_T\leq M^{-2}$ from~\eqref{eq:constants}, $\rho\leq\log\de_0$, the bound $M$ on the
weights and the compatibility of every entry of positive weight with the partial packing.
\end{proof}

\parhead{Acknowledgement.} The last author would like to thank Debsoumya Chakraborti, Joanna Lada, and Matías Pavez-Signé for initial discussions during the LSE Winter Workshop 2025.

\parhead{Use of AI tools.} The authors made substantial use of ChatGPT (OpenAI) and Claude (Anthropic) in developing the arguments and preparing the text and figures of this paper. The authors have verified all results and take full responsibility for the content of the paper.

\phantomsection

\par\medskip
{\footnotesize\noindent
Department of Mathematical Sciences, KAIST, Daejeon, South Korea\par
\noindent Dong Yeap Kang \quad \texttt{bfsdfs@gmail.com}\par
\noindent Jaehoon Kim \quad \texttt{jaehoon.kim@kaist.ac.kr}\par}

\par\medskip
{\footnotesize\noindent
Department of Mathematics, London School of Economics and Political Science, London, United Kingdom\par
\noindent 
Lu-Ming Zhang \quad \texttt{l.zhang100@lse.ac.uk}\par}

\end{document}